\pdfoutput=1
\documentclass[11pt,reqno]{amsart}
\usepackage[a4paper,margin=2.5cm]{geometry}
\usepackage{amsmath,amssymb,amsthm}
\usepackage[hidelinks]{hyperref}
\hypersetup{pdftitle={An exact Rademacher-type formula for the number of plane partitions},
  pdfauthor={Raphael Schumacher}}

\newtheorem{theorem}{Theorem}[section]
\newtheorem{lemma}[theorem]{Lemma}
\newtheorem{proposition}[theorem]{Proposition}
\newtheorem{corollary}[theorem]{Corollary}
\theoremstyle{definition}
\newtheorem{definition}[theorem]{Definition}
\theoremstyle{remark}
\newtheorem{remark}[theorem]{Remark}

\newcommand{\e}{\mathrm{e}}
\newcommand{\PL}{\mathrm{PL}}
\newcommand{\re}{\operatorname{Re}}
\newcommand{\im}{\operatorname{Im}}
\newcommand{\Ei}{\mathrm{Ei}}
\newcommand{\Log}{\operatorname{Log}}
\newcommand{\fa}{\mathfrak a}
\newcommand{\fb}{\mathfrak b}
\newcommand{\cG}{\mathcal G}
\numberwithin{equation}{section}

\title[An exact Rademacher-type formula for plane partitions]{An exact Rademacher-type formula for the number of plane partitions}
\author{Raphael Schumacher}
\email{raphschu@student.ethz.ch}
\date{December 24, 2026}
\subjclass[2020]{Primary 11P82; Secondary 05A17, 11P55, 33B20, 33E12}
\keywords{plane partitions, MacMahon function, circle method, Rademacher series, Ford circles, exponential integral, Wright function}

\begin{document}
\begin{abstract}
Let $\PL(n)$ be the number of plane partitions of $n$, with generating function $M(q)=\prod_{m\ge1}\frac{1}{(1-q^m)^{m}}$.
Since $M$ is not a modular form, Rademacher's method does not by itself give a convergent expansion of $\PL(n)$, and the known circle-method series for $\PL(n)$ are asymptotic.
We prove exact formulas of Rademacher type. The main result expresses $\PL(n)$ as a convergent series, over all fractions $h/k$, of series of Wright functions with explicit real coefficients.
The key step is a closed formula for $\log(M)$ near every root of unity, valid in the whole right half-plane: besides the classical main terms it contains an absolutely convergent series of the exponential integrals $E_{1}$ and $\mathrm{Ei}$ at the multiples of $4\pi^2/(k^2z)$.
Inserted into Rademacher's integral over Ford circles, it gives $\PL(n)$ as an absolutely convergent sum of contour integrals, with an explicit bound for the remainder after the fractions with $k\le K$; in particular $O(n^{1/3})$ denominators determine $\PL(n)$.
The series of Wright functions results from expanding each integrand at an arbitrary point of the positive real axis; the formula is stated explicitly for two choices of these points, the simplest one and one for which the series converge fast.
As an illustration, the formula with $k\le147$, evaluated numerically, reproduces all $402$ digits of $\PL(10000)$.
\end{abstract}

\maketitle
\markboth{\shorttitle}{\shorttitle}

\section{Introduction and main results}

\subsection{Background}\label{sec:background}
A plane partition of $n$ is an array $(\pi_{ij})_{i,j\ge1}$ of non-negative integers, non-increasing along rows and columns, with $\sum\pi_{ij}=n$; see \cite[Chapter~11]{Andrews} and \cite[Section~7.20]{Stanley}.
MacMahon \cite{MacMahon} showed that their number $\PL(n)$ has the generating function
\[
M(q)=\sum_{n\ge0}\PL(n)q^n=\prod_{m\ge1}\frac{1}{(1-q^m)^{m}}\qquad(|q|<1).
\]
Wright \cite{Wright31} obtained the asymptotic expansion of $\PL(n)$ by the circle method; its leading term is
\[
\PL(n)\sim\frac{\zeta(3)^{7/36}\,\e^{\zeta'(-1)}}{2^{11/36}\sqrt{3\pi}\,n^{25/36}}\exp\Big(3\,\zeta(3)^{1/3}\Big(\frac n2\Big)^{2/3}\Big).
\]
(As noted in \cite{MK} and \cite{OPR}, the constant printed in \cite{Wright31} is off by a factor $\sqrt3$; the formula above is the corrected one. See Section~\ref{sec:checks}\,(v) for a numerical value.)

For the ordinary partition function $p(n)$, Hardy and Ramanujan \cite{HR} obtained an asymptotic series whose terms belong to the fractions $h/k$, and Rademacher \cite{Rademacher37,Rademacher43} turned it into an exact convergent series; both rest on the modular transformation of $\prod_m\frac{1}{1-q^m}$.
The function $M$ has no such transformation.
Almkvist \cite{Almkvist91,Almkvist93,Almkvist98} derived formulas of Hardy--Ramanujan--Rademacher shape for $\PL(n)$ and for the coefficients of other non-modular products, in part by formal computations.
Govindarajan and Prabhakar \cite{GP} revisited Almkvist's formula for $\PL(n)$ by the circle method, modified it and estimated the errors; they showed that it is still only an asymptotic series, and that its optimal truncation nevertheless reproduces $\PL(n)$ exactly for $n$ up to about $6400$.
Wright's method with explicit error terms was used by Ono, Pujahari and Rolen \cite{OPR} to prove that $\PL(n)$ is log-concave for $n\ge12$.

The obstruction to an exact formula is the following. Near a root of unity $e(h/k)$ the function $\log M$ consists of two main terms, a constant, a linear term, and a remaining function $T_{h,k}(z)$ which does not vanish identically (for the partition function its analogue vanishes).
The expansion of $T_{h,k}$ in powers of $z$ diverges; inserted term by term, it leads to asymptotic series of the kind just mentioned (Remark~\ref{rem:series}).
In this paper $T_{h,k}$ is determined in closed form: Theorem~\ref{thm:logM} gives $\log M(e(h/k)\e^{-z})$ for all $z$ in the right half-plane, by an absolutely convergent series in the exponential integrals of the numbers $4\pi^2N/(k^2z)$, $N=1,2,\dots$; the dual nome $\e^{-4\pi^2/(k^2z)}$ enters only through the jump of $\Ei$ across its cut.
Inserted into Rademacher's integral over Ford circles, this gives $\PL(n)$ as an absolutely convergent sum of contour integrals, with an explicit bound for the remainder after finitely many fractions (Theorem~\ref{thm:main}).
Finally, expanding each integrand at a point $z_k>0$ of the positive real axis, where it is analytic, instead of at $z=0$, gives a convergent series of Wright functions with explicit real coefficients (Theorem~\ref{thm:real}). The points $z_k$ are at our disposal; Corollaries~\ref{cor:top} and~\ref{cor:fast} give the formula for two explicit choices.
To our knowledge these are the first exact convergent formulas of Rademacher type for $\PL(n)$.

\subsection{Notation}
Throughout, $k\ge1$ and $0\le h<k$ are integers with $(h,k)=1$, and $\bar h$ is an inverse of $h$ modulo $k$ ($\bar h=0$ if $k=1$); such a pair is called a fraction $h/k$. For a given $k$ we put
\[
a=\frac{\zeta(3)}{k^3},\qquad\mu=\frac k{12}.
\]
We write
\[
e(t)=\e^{2\pi it},\qquad \sigma_{s}(N)=\sum_{d\mid N}d^{s},\qquad \zeta(s,x)=\sum_{j\ge0}\frac{1}{(j+x)^{s}},
\]
$B_1(t)=t-\frac12$, $B_2(t)=t^2-t+\frac16$, $((t))=t-\lfloor t\rfloor-\frac12$ for $t\notin\mathbb Z$ and $((t))=0$ for $t\in\mathbb Z$; $\gamma$ is Euler's constant, $\psi=\Gamma'/\Gamma$, and $\Log$ is the principal logarithm on $\mathbb C\setminus(-\infty,0]$.
The exponential integrals are defined by their power series \cite[\S6.6]{DLMF},
\begin{equation}\label{eq:E1Ei}
\begin{aligned}
E_1(x)&=-\gamma-\Log x-\sum_{r\ge1}\frac{(-x)^r}{r\cdot r!}&&(x\in\mathbb C\setminus(-\infty,0]),\\
\Ei(x)&=\gamma+\Log x+\sum_{r\ge1}\frac{x^r}{r\cdot r!}&&(\re x>0);
\end{aligned}
\end{equation}
both are analytic, and for $x>0$ they are the usual functions $E_1(x)=\int_x^\infty \e^{-s}\frac{ds}{s}$ and $\Ei(x)=\mathrm{PV}\!\int_{-\infty}^x\e^{s}\frac{ds}{s}$.
For real $c<0$ we put $\Ei(c)=-E_1(-c)$, the value of the real exponential integral on the negative axis. Let
\begin{equation}\label{eq:ab}
\begin{aligned}
\fa(x)&=1-\frac2x+(1-x)\,\e^{x}E_1(x)&&(x\in\mathbb C\setminus(-\infty,0]),\\
\fb(x)&=1+\frac2x-(1+x)\,\e^{-x}\Ei(x)&&(\re x>0).
\end{aligned}
\end{equation}

\begin{definition}\label{def:const}
For every fraction $h/k$ put
\[
c_{h,k}=k\,\zeta'(-1)+\frac k{12}\log k+\frac k2\sum_{j=1}^{k-1}B_2\Big(\frac jk\Big)\log\Big|2\sin\frac{\pi hj}{k}\Big|,\qquad
\delta_{h,k}=-\frac{1}{2\pi^3}\sum_{r=1}^{k-1}\Big(\!\Big(\frac{\bar hr}{k}\Big)\!\Big)\,\zeta\Big(3,\frac rk\Big),
\]
and, for $\re z>0$,
\begin{equation}\label{eq:T}
T_{h,k}(z)=\frac{k}{2\pi^2}\sum_{N=1}^{\infty}\sigma_{-2}(N)\Big[e\Big(\frac{\bar hN}{k}\Big)\,\fa(x_N)+e\Big(-\frac{\bar hN}{k}\Big)\,\fb(x_N)\Big],\qquad x_N=\frac{4\pi^2N}{k^2z}.
\end{equation}
\end{definition}
Both constants are real; $c_{0,1}=\zeta'(-1)$, $\delta_{0,1}=\delta_{1,2}=0$, and $c_{k-h,k}=c_{h,k}$, $\delta_{k-h,k}=-\delta_{h,k}$, because $-\bar h$ is an inverse of $k-h$ modulo $k$.
The series \eqref{eq:T} converges absolutely and locally uniformly in $\re z>0$ (Lemma~\ref{lem:Tbound}). The notation $x_N$ is kept throughout; it depends on $k$ and $z$.

\subsection{Main results}\label{sec:mainresults}

The main result expresses $\PL(n)$ as a convergent series of the Wright functions \cite{Wright33}, \cite[\S10.46]{DLMF}
\[
W_{\frac12,s}(x)=\sum_{m\ge0}\frac{x^m}{m!\,\Gamma(\frac m2+s)}\qquad(s\in\mathbb R,\ x\in\mathbb C),
\]
with real coefficients. For real $c\ne0$ let
\[
\chi_0(c)=1-(1+c)\,\e^{-c}\Ei(c),
\]
and let $\chi_p(c)$ $(p\ge0)$ be the Taylor coefficients in $\chi_0\big(\frac c{1+w}\big)=\sum_{p\ge0}\chi_p(c)w^p$; the function $w\mapsto\chi_0(c/(1+w))$ is analytic in $|w|<1$ and real for real $w$ (Lemma~\ref{lem:psi0}).
For every $k\ge1$ choose a number $z_k>0$, the centre of the expansion, and put $y_N=4\pi^2N/(k^2z_k)$. For $p\ge0$ and every fraction $h/k$ put, with $[p\le1]=1$ for $p=0,1$ and $[p\le1]=0$ otherwise,
\begin{equation}\label{eq:alphabeta}
\begin{aligned}
\alpha^{(h,k)}_p&=\frac{k}{2\pi^2}\sum_{N\ge1}\sigma_{-2}(N)\cos\frac{2\pi\bar hN}{k}\,\Big[\chi_p(y_N)+\chi_p(-y_N)\Big],\\
\beta^{(h,k)}_p&=\delta_{h,k}\,z_k\,[p\le1]+\frac{k}{2\pi^2}\sum_{N\ge1}\sigma_{-2}(N)\sin\frac{2\pi\bar hN}{k}\,\Big[\chi_p(-y_N)-\chi_p(y_N)-\frac{4}{y_N}[p\le1]\Big],
\end{aligned}
\end{equation}
and $\ell^{(h,k)}_p=\alpha^{(h,k)}_p+i\beta^{(h,k)}_p$. Define $\varphi^{(h,k)}_p=r^{(h,k)}_p\exp\big(i\theta^{(h,k)}_p\big)$ with $r^{(h,k)}_p\ge0$ and $\theta^{(h,k)}_p\in\mathbb R$ by $\sum_{p\ge0}\varphi_pw^p=\exp\big(\sum_{p\ge0}\ell_pw^p\big)$, that is (the superscripts being omitted),
\[
\varphi_0=\e^{\ell_0},\qquad p\,\varphi_p=\sum_{j=1}^{p}j\,\ell_j\,\varphi_{p-j}\quad(p\ge1).
\]

\begin{theorem}\label{thm:real}
For every choice of the centres $z_k>0$ the series \eqref{eq:alphabeta} converge absolutely, and for every integer $n\ge1$
\[
\PL(n)=\frac12\sum_{k=1}^{\infty}\Big(\frac{\zeta(3)}{k^3}\Big)^{\frac{k+12}{24}}\sum_{p=0}^{\infty}A_{k,p}(n)\sum_{q=0}^{p}(-1)^{p-q}\binom pq\Big(\frac{1}{z_k}\sqrt{\frac{\zeta(3)}{k^3}}\Big)^{q}\,W_{\frac12,\frac{k+36+12q}{24}}\Big(n\sqrt{\frac{\zeta(3)}{k^3}}\Big),
\]
where the coefficients are real:
\[
A_{k,p}(n)=\sum_{\substack{0\le h\le k/2\\(h,k)=1}}\varepsilon_h\,\e^{c_{h,k}}\,r^{(h,k)}_p\cos\Big(\frac{2\pi nh}{k}-\theta^{(h,k)}_p\Big),\qquad \varepsilon_h=\begin{cases}1,&h=0\text{ or }2h=k,\\2,&\text{otherwise.}\end{cases}
\]
The series over $k$ converges absolutely, and for every $k$ the series over $p$ converges absolutely; its remainder is bounded explicitly in Theorem~\ref{thm:inner}.
\end{theorem}

\begin{corollary}[The tops of the Ford circles]\label{cor:top}
For every fraction $h/k$ and every $p\ge0$ put
\begin{align*}
\alpha^{(h,k)}_p&=\frac{k}{2\pi^2}\sum_{N\ge1}\sigma_{-2}(N)\cos\frac{2\pi\bar hN}{k}\,\Big[\chi_p(2\pi N)+\chi_p(-2\pi N)\Big],\\
\beta^{(h,k)}_p&=\frac{2\pi\,\delta_{h,k}}{k^2}\,[p\le1]+\frac{k}{2\pi^2}\sum_{N\ge1}\sigma_{-2}(N)\sin\frac{2\pi\bar hN}{k}\,\Big[\chi_p(-2\pi N)-\chi_p(2\pi N)-\frac{2}{\pi N}[p\le1]\Big],
\end{align*}
and define $\varphi^{(h,k)}_p=r^{(h,k)}_p\exp\big(i\theta^{(h,k)}_p\big)$ and $A_{k,p}(n)$ by these numbers as above. Then, for every integer $n\ge1$,
\[
\PL(n)=\frac12\sum_{k=1}^{\infty}\Big(\frac{\zeta(3)}{k^3}\Big)^{\frac{k+12}{24}}\sum_{p=0}^{\infty}A_{k,p}(n)\sum_{q=0}^{p}(-1)^{p-q}\binom pq\Big(\frac{\sqrt{k\,\zeta(3)}}{2\pi}\Big)^{q}\,W_{\frac12,\frac{k+36+12q}{24}}\Big(n\sqrt{\frac{\zeta(3)}{k^3}}\Big).
\]
\end{corollary}

\begin{corollary}[Fast centres]\label{cor:fast}
Let $n\ge1$ be an integer, let $n_0=\frac{256\,\pi^6}{27\,\zeta(3)^2}=6308.489\ldots$, and let
\[
\lambda_n=\Big(\sqrt{1+\frac{n_0}{4n}}+1\Big)^{1/3}-\Big(\sqrt{1+\frac{n_0}{4n}}-1\Big)^{1/3},
\]
the positive root of $\lambda^3+\dfrac{4\pi^2}{\zeta(3)^{2/3}\,n^{1/3}}\,\lambda=2$. Define $\alpha^{(h,k)}_p$, $\beta^{(h,k)}_p$, $\varphi^{(h,k)}_p=r^{(h,k)}_p\exp\big(i\theta^{(h,k)}_p\big)$ and $A_{k,p}(n)$ as above, with
\[
z_k=\frac{\lambda_n}{k}\Big(\frac{\zeta(3)}{n}\Big)^{1/3},\qquad y_N=\frac{4\pi^2N}{\lambda_n\,k}\Big(\frac{n}{\zeta(3)}\Big)^{1/3}.
\]
Then
\[
\PL(n)=\frac12\sum_{k=1}^{\infty}\Big(\frac{\zeta(3)}{k^3}\Big)^{\frac{k+12}{24}}\sum_{p=0}^{\infty}A_{k,p}(n)\sum_{q=0}^{p}(-1)^{p-q}\binom pq\Big(\frac{\zeta(3)\,n^2}{\lambda_n^6\,k^3}\Big)^{\frac q6}\,W_{\frac12,\frac{k+36+12q}{24}}\Big(n\sqrt{\frac{\zeta(3)}{k^3}}\Big).
\]
\end{corollary}

Corollary~\ref{cor:top} is the theorem for the tops $z_k=2\pi/k^2$ of the Ford circles, for which the formula is simplest, and Corollary~\ref{cor:fast} is the theorem for centres for which the series over $p$ converge fast. The two choices are explained and compared in Section~\ref{sec:centres}.

In all three formulas the $q$-sum is the $p$-th forward difference, at $q=0$, of the sequence
\[
q\mapsto\Big(\frac{\sqrt a}{z_k}\Big)^{q}\,W_{\frac12,\frac{k+36+12q}{24}}\big(n\sqrt a\big)\qquad(q=0,1,2,\dots).
\]
The order of the summations over $p$ and $q$ must be kept: after an interchange the inner series would be, formally, the Taylor series of $\sum_p\varphi_pw^p$ and of its derivatives at the point $w=-1$, which corresponds to the singular point $z=0$.

The coefficients $A_{k,p}(n)$ take the place of the sums $A_k(n)$ of Rademacher's series for the partition function $p(n)$ \cite{Rademacher37}, \cite[\S5.7]{Apostol}:
\[
A_k(n)=\sum_{\substack{0\le h<k\\(h,k)=1}}\e^{\pi i\,s(h,k)-2\pi inh/k},\qquad A_{k,p}(n)=\sum_{\substack{0\le h<k\\(h,k)=1}}\e^{c_{h,k}-2\pi inh/k}\,\varphi^{(h,k)}_p ,
\]
where $s(h,k)$ is the Dedekind sum, and the second formula is the complex form of the definition in Theorem~\ref{thm:real} (the terms of $h$ and $k-h$ are complex conjugate; see the end of Section~\ref{sec:wright}).
For $k=1,2$ all $\beta_p$ vanish, so that $A_{1,p}(n)=\e^{\zeta'(-1)}\varphi^{(0,1)}_p$ and $A_{2,p}(n)=(-1)^n\e^{c_{1,2}}\varphi^{(1,2)}_p$.

The main step of the proof is an exact formula for $\log M$ near every root of unity.

\begin{theorem}\label{thm:logM}
For $\re z>0$, with $\Log M(q)=\sum_{m\ge1}\sigma_2(m)q^m/m$ $(|q|<1)$,
\begin{equation}\label{eq:logM}
\Log M\big(e(\tfrac hk)\e^{-z}\big)=\frac{\zeta(3)}{k^3z^2}+\frac k{12}\Log z+c_{h,k}+i\delta_{h,k}\,z+T_{h,k}(z).
\end{equation}
For $k=1$: $\ \Log M(\e^{-z})=\dfrac{\zeta(3)}{z^2}+\dfrac{\Log z}{12}+\zeta'(-1)+\dfrac1{2\pi^2}\displaystyle\sum_{N\ge1}\sigma_{-2}(N)\,\big(\fa+\fb\big)\Big(\frac{4\pi^2N}{z}\Big)$.
\end{theorem}

Since $\fa(x)$ and $\fb(x)$ are $O(1/|x|^2)$ along every ray in the open right half-plane (Lemma~\ref{lem:abbound}), \eqref{eq:logM} contains the asymptotic expansion of $\log M$ near a root of unity, whose main terms are classical \cite{Wright31,Almkvist98}; the point of \eqref{eq:logM} is that it is exact.
By \eqref{eq:E1Ei}, $\Ei(x)=-E_1(-x)\mp i\pi$ for $\re x>0$ and $\mp\im x>0$, so $\fb(x)=\fa(-x)\pm i\pi(1+x)\e^{-x}$ there. The exponentially small terms $\pm i\pi(1+x_N)\e^{-x_N}$ are powers of the dual nome $\e^{-4\pi^2/(k^2z)}$, and the line $\im z=0$ is their Stokes line.

Theorem~\ref{thm:logM} turns Rademacher's path integral into the exact formula of Theorem~\ref{thm:main} below. Expanding $\exp T_{h,k}$ in its integrals gives a series whose first term is a Wright function.

\begin{corollary}\label{cor:series}
For $\lambda\in\mathbb R$ and $v\in\mathbb C$ let
\[
F_\lambda(v)=\frac{a^{(\lambda+1)/2}}{2}\,W_{\frac12,\frac{\lambda+3}2}\big(v\sqrt a\big)=\frac{a^{(\lambda+1)/2}}{2}\sum_{j\ge0}\frac{(v\sqrt a)^j}{j!\,\Gamma\big(\frac{\lambda+j+3}{2}\big)}\qquad\Big(a=\frac{\zeta(3)}{k^3}\Big).
\]
Then, for every $n\ge1$ and all radii $\rho=\rho_{h,k}>0$,
\begin{multline*}
\PL(n)=\sum_{k=1}^{\infty}\sum_{\substack{0\le h<k\\(h,k)=1}}\e^{\,c_{h,k}-2\pi inh/k}\Big[F_{k/12}\big(n+i\delta_{h,k}\big)\\
+\sum_{r\ge1}\frac{1}{r!}\,\frac1{2\pi i}\oint_{|z-\rho|=\rho}z^{k/12}\,\e^{a/z^2+(n+i\delta_{h,k})z}\,T_{h,k}(z)^r\,dz\Big].
\end{multline*}
\end{corollary}
The first term ($k=1$, $r=0$) is $\frac12\,\e^{\zeta'(-1)}\zeta(3)^{13/24}\,W_{\frac12,\frac{37}{24}}\big(n\sqrt{\zeta(3)}\big)$; for $n=10$ it equals $498.01$, while $\PL(10)=500$.

\begin{remark}\label{rem:series}
(a) For the partition function $p(n)$ the analogue of $T_{h,k}$ vanishes identically, and the analogue of \eqref{eq:main} is Rademacher's series, with Bessel functions in place of the integrals.
For $M(q)$ the function $T_{h,k}$ is not zero, and of the terms of Corollary~\ref{cor:series} only those with $r=0$ are classical special functions.

(b) By Proposition~\ref{prop:computing} and Lemma~\ref{lem:abJ}, $T_{h,k}(z)$ has the asymptotic expansion $\sum_{m\ge2}d_{h,k}(m)z^m$ as $z\to0$ in every sector $|\arg z|\le\phi_0<\frac\pi2$, with explicit coefficients; for instance $T_{0,1}(z)=-\frac{z^2}{2880}-\frac{z^4}{725760}-\cdots$.
Inserting this expansion term by term into \eqref{eq:main} gives an asymptotic series of the kind studied in \cite{Almkvist98,GP}.
It diverges, because the coefficients grow factorially; for example $d_{0,1}(m)=0$ for odd $m$ and $d_{0,1}(m)\sim-\frac{(m+1)\,(m-1)!}{\pi^2\,(4\pi^2)^m}$ as $m\to\infty$ through even values. Its smallest term at a point $z>0$ has about the size of the dual nome $\e^{-4\pi^2/(k^2z)}$, so that a truncated expansion, inserted into \eqref{eq:main}, leaves an error of roughly the size
\[
\exp\Big(\min_{z>0}\Big[\frac{\zeta(3)}{k^3z^2}-\frac{4\pi^2}{k^2z}+nz\Big]\Big).
\]
For $k=1$ this quantity exceeds $1$ exactly when $n>256\pi^6/(27\zeta(3)^2)=6308.5$, in agreement with the range $n\lesssim6400$ found in \cite{GP}.
This is why $T_{h,k}$ is kept in closed form in \eqref{eq:main}, and why the expansion in Theorem~\ref{thm:real} is made at a point $z_k>0$ and not at $z=0$.
\end{remark}

In terms of contour integrals the result reads as follows; by Theorem~\ref{thm:logM} the integrand is $\e^{-c_{h,k}}M(e(\frac hk)\e^{-z})\e^{nz}$.

\begin{theorem}\label{thm:main}
For every integer $n\ge1$ and every choice of radii $\rho=\rho_{h,k}>0$,
\begin{equation}\label{eq:main}
\PL(n)=\sum_{k=1}^{\infty}\ \sum_{\substack{0\le h<k\\(h,k)=1}}\e^{\,c_{h,k}-2\pi inh/k}\ \frac{1}{2\pi i}\oint_{|z-\rho|=\rho}z^{k/12}\exp\Big(\frac{\zeta(3)}{k^3z^2}+(n+i\delta_{h,k})\,z+T_{h,k}(z)\Big)\,dz .
\end{equation}
The circles are positively oriented, $z^{k/12}=\exp(\frac k{12}\Log z)$, and the integrand, continuous on the circle minus $\{0\}$, tends to $0$ at $z=0$.
The integrals do not depend on $\rho$. The double series converges absolutely, and for every $K\ge0$ the sum of the terms with $k>K$ has modulus at most
\begin{equation}\label{eq:rem}
\frac{135}{K+1}\exp\Big(\frac{2\pi n}{(K+1)^2}+\frac{0.116}{K+1}-0.02367\,(K+1)\Big).
\end{equation}
\end{theorem}

The terms of $h$ and $k-h$ are complex conjugate, so the sum is real. The bound \eqref{eq:rem} decreases in $K$, and it is below $\frac12$ for $K\ge62,\,65,\,85,\,147,\,296$ when $n=1,\,10^2,\,10^3,\,10^4,\,10^5$; then $\PL(n)$ is the integer nearest to the sum over $k\le K$.
In general \eqref{eq:rem} is below $\frac12$ as soon as $K+1\ge\max\{230,\ 6.5\,n^{1/3}\}$: then $2\pi n/(K+1)^2\le0.02288\,(K+1)$, so that \eqref{eq:rem} is at most $\frac{135}{230}\exp(-0.00079\cdot230+0.116/230)<0.49$.
Thus $O(n^{1/3})$ denominators $k$, that is $O(n^{2/3})$ fractions, determine $\PL(n)$.

\subsection{Two explicit choices of the centres}\label{sec:centres}
Theorem~\ref{thm:real} holds for every choice of the centres $z_k$. The contributions of the single fractions $h/k$ do not depend on this choice; what depends on it is the form of the coefficients and the speed at which the series over $p$ converge.
Corollaries~\ref{cor:top} and~\ref{cor:fast} state the result for two choices: the simplest one, and one for which the series over $p$ converge fast.

\emph{The tops.} Corollary~\ref{cor:top} is Theorem~\ref{thm:real} for $z_k=2\pi/k^2$, the point opposite to $0$ on the circle $|z-\pi/k^2|=\pi/k^2$, which is the Ford circle of $h/k$ in the variable $z$ (Section~\ref{sec:proofmain}). For these centres $y_N=2\pi N$, $\delta_{h,k}z_k=2\pi\delta_{h,k}/k^2$, $4/y_N=2/(\pi N)$ and $\frac1{z_k}\sqrt{\zeta(3)/k^3}=\sqrt{k\,\zeta(3)}/(2\pi)$.
The numbers $\chi_p(\pm2\pi N)$ are absolute constants, and the coefficients $\alpha_p$, $\beta_p$, $r_p$, $\theta_p$ do not depend on $n$: in Corollary~\ref{cor:top} the number $n$ enters only through the argument of the Wright functions and through the angles $2\pi nh/k$ in $A_{k,p}(n)$. For $k=1$,
\begin{gather*}
\ell_0=-0.016307552699,\qquad\varphi_0=0.983824695581,\qquad \varphi_1=-0.033725389394,\\
\varphi_2=-0.011350441605,\qquad \varphi_3=0.014082320608 .
\end{gather*}

\emph{The fast centres.} Corollary~\ref{cor:fast} is Theorem~\ref{thm:real} for $z_k=\frac{\lambda_n}{k}(\zeta(3)/n)^{1/3}$. Here $\frac1{z_k}\sqrt{\zeta(3)/k^3}=\frac1{\lambda_n}\big(\zeta(3)\,n^2/k^3\big)^{1/6}$, and by Cardano's formula $z_k$ is the positive root of
\[
n\,z^3+\frac{4\pi^2}{k^2}\,z=\frac{2\,\zeta(3)}{k^3}.
\]
So $z_k$ is the point at which the function $\frac{\zeta(3)}{k^3z^2}-\frac{4\pi^2}{k^2z}+nz$ of Remark~\ref{rem:series}(b) is smallest on the positive axis: the saddle point of the product of the main term $\e^{\zeta(3)/(k^3z^2)+nz}$ and of the dual nome $\e^{-4\pi^2/(k^2z)}$. The number $n_0$ is the threshold found in that remark.
As $n\to\infty$, $\lambda_n\to2^{1/3}$ and $z_k\sim z_k^*$, where
\[
z_k^*=\Big(\frac{2\,\zeta(3)}{k^3n}\Big)^{1/3}
\]
is the saddle point of the main term alone. For the centres $z_k^*$ the factor in the $q$-sum is $\big(\zeta(3)\,n^2/(4k^3)\big)^{q/6}$, and $\lambda_n$ does not occur; the price is a larger number of terms of the series over $p$: for $n=10^4$ and the denominators $k\le147$, 10258 terms in all against 7228 (Section~\ref{sec:numerics}).

\emph{The number of terms.} The number of terms of the series over $p$ needed for a given accuracy depends strongly on the centres. With the tops, the terms for the denominator $k$ become small only after about $2\pi n/k^2$ of them; with the centres of Corollary~\ref{cor:fast} the number of terms needed is of the order $n^{2/3}/k$. For $n=10^4$ and $k=1$ this means about $6.5\cdot10^4$ terms against $454$.
Section~\ref{sec:choice} explains this and compares centres of the form $c\,z_k^*$ numerically. For the small denominators, which need the most terms, the centres of Corollary~\ref{cor:fast} are close to the best ones found; for large $k$ smaller centres would save some terms.
The best centre depends on $k$, on $n$ and on the accuracy wanted, and we have no proof that the centres of Corollary~\ref{cor:fast} are optimal in any sense; this is why we call them fast, and not fastest.

\begin{remark}\label{rem:variant}
The centre $z_k$ of Corollary~\ref{cor:fast} lies beyond the top $2\pi/k^2$ of the Ford circle when $k>k_0=\frac{2\pi}{\lambda_n}\big(\frac{n}{\zeta(3)}\big)^{1/3}$, and for large $k$ smaller centres need fewer terms (Section~\ref{sec:choice}). The centres
\[
z_k'=\frac{z_k}{1+k/k_0},\qquad\text{that is,}\qquad\frac1{z_k'}=\frac1{z_k}+\frac{k^2}{2\pi},
\]
are close to $z_k$ for small $k$ and lie below the tops for all $k$. For them $y_N$ and the factor in the $q$-sum are the sums of those of Corollaries~\ref{cor:top} and~\ref{cor:fast}:
\[
y_N=2\pi N+\frac{4\pi^2N}{\lambda_n\,k}\Big(\frac{n}{\zeta(3)}\Big)^{1/3},\qquad
\frac1{z_k'}\sqrt{\frac{\zeta(3)}{k^3}}=\Big(\frac{\zeta(3)\,n^2}{\lambda_n^6\,k^3}\Big)^{1/6}+\frac{\sqrt{k\,\zeta(3)}}{2\pi}.
\]
In our experiments these centres needed the fewest terms of all centres tried, ten to sixteen per cent fewer than those of Corollary~\ref{cor:fast} (Section~\ref{sec:choice}). We have no explanation for this beyond the experiments.
\end{remark}

\subsection{Organization of the paper}
Section~\ref{sec:ab} collects the properties of $\fa$ and $\fb$. Section~\ref{sec:pf} gives the partial-fraction (digamma) form of $\log M$, and Section~\ref{sec:logM} proves Theorem~\ref{thm:logM}.
Sections~\ref{sec:digamma} and~\ref{sec:ford} prove a uniform bound for $M$ on the Ford circles, and Section~\ref{sec:proofmain} proves Theorem~\ref{thm:main} and Corollary~\ref{cor:series}.
Section~\ref{sec:wright} expands each integral at an arbitrary point $z_k>0$ into a series of Wright functions, with an explicit remainder, and proves Theorem~\ref{thm:real}.
Section~\ref{sec:numerics} evaluates the series for $n=10^4$ with the centres of Corollary~\ref{cor:fast} and compares different centres, and Section~\ref{sec:conclusion} contains concluding remarks.

\section{The functions \texorpdfstring{$\fa$ and $\fb$}{a and b}}\label{sec:ab}

\begin{lemma}\label{lem:abrep}
{\rm(a)} For $\re x>0$, $\ \e^{x}E_1(x)=\displaystyle\int_0^\infty\frac{\e^{-xt}}{1+t}\,dt$.

{\rm(b)} Let $L_\pm$ be the ray $\{r\e^{\pm i\pi/4}:r\ge0\}$ from $0$ to $\infty$. For $\re x>0$ and $\mp\im x\ge0$ (upper sign: $\im x\le0$),
\[
\e^{-x}\Ei(x)=\int_{L_\pm}\frac{\e^{-xt}}{1-t}\,dt\mp\pi i\,\e^{-x}.
\]
{\rm(c)} For real $x>0$, $\e^{-x}\Ei(x)=\mathrm{PV}\!\displaystyle\int_0^\infty\frac{\e^{-xt}}{1-t}\,dt$, the mean of the two formulas in {\rm(b)}.

{\rm(d)} For $\re x>0$ and $\mp\im x>0$: $E_1(-x)=-\Ei(x)\mp i\pi$, hence $\fa(-x)=\fb(x)\mp i\pi(1+x)\e^{-x}$.
\end{lemma}
\begin{proof}
(a) For $x>0$, $E_1(x)=\int_1^\infty \e^{-xs}\frac{ds}{s}$, and $s=1+t$ gives the formula. Both sides are analytic in $\re x>0$ (the integral converges locally uniformly), so it holds there.

(c) For $x>0$ substitute $s=x(1-t)$ in $\Ei(x)=\mathrm{PV}\!\int_{-\infty}^{x}\e^s\frac{ds}{s}$; the singularity $s=0$ corresponds to $t=1$.

(b) Let $x>0$ and $v(t)=\e^{-xt}/(1-t)$, which has a simple pole at $t=1$ with residue $-\e^{-x}$. Let $C_+$ be the positive real axis with a small segment around $1$ replaced by a semicircle above $1$. The semicircle runs clockwise around the pole, so $\int_{C_+}v=\mathrm{PV}\!\int_0^\infty v-\pi i\,(-\e^{-x})$, i.e.\ $\mathrm{PV}\!\int_0^\infty v=\int_{C_+}v-\pi i\,\e^{-x}$.
The sector $0\le\arg t\le\pi/4$ above $C_+$ contains no pole, and $|v(t)|\le\e^{-x\re t}/|1-t|$ decays there, so $C_+$ may be turned into $L_+$. By (c) this proves the upper formula for $x>0$.
For $\re(x\e^{i\pi/4})>0$, i.e.\ $-\frac{3\pi}4<\arg x<\frac\pi4$, the integral over $L_+$ converges locally uniformly and is analytic in $x$; since $\e^{-x}\Ei(x)$ is analytic in $\re x>0$, the identity extends to $-\frac\pi2<\arg x<\frac\pi4$, which contains the set $\re x>0$, $\im x\le0$. The lower formula follows in the same way with a semicircle below $1$ and the ray $L_-$.

(d) If $\re x>0$ and $\im x<0$, then $\arg x\in(-\frac\pi2,0)$, so $-x$ has the argument $\arg x+\pi\in(\frac\pi2,\pi)$ and $\Log(-x)=\Log x+i\pi$. Inserting this in the series \eqref{eq:E1Ei} gives $E_1(-x)=-\gamma-\Log x-i\pi-\sum_r x^r/(r\cdot r!)=-\Ei(x)-i\pi$. The other sign is the same, and the identity for $\fa$ follows from \eqref{eq:ab}.
\end{proof}

\begin{lemma}\label{lem:abbound}
For $m\ge3$ let $\iota_m=\int_0^\infty\frac{dr}{(r^2-\sqrt2\,r+1)^{m/2}}$, so that $\iota_3=2+\sqrt2$ and $\iota_4=\big(\frac{3\pi}8+\frac14\big)2^{3/2}<4.0393$, and let $C_{\fb}=3+2\iota_3+6\iota_4<34.07$. For $\re x>0$,
\[
|\fa(x)|\le\frac{6}{|x|^2},\qquad |\fb(x)|\le\frac{C_{\fb}}{|x|^2}+\pi|1+x|\,\e^{-\re x}.
\]
Moreover $\fa$ and $\fb$ are analytic in $\re x>0$, and $\overline{\fa(x)}=\fa(\bar x)$, $\overline{\fb(x)}=\fb(\bar x)$.
\end{lemma}
\begin{proof}
Analyticity follows from \eqref{eq:E1Ei}; the symmetry from the real coefficients of the series and $\overline{\Log x}=\Log\bar x$.
For $J_m=\int_0^\infty\e^{-xt}\frac{dt}{(1+t)^{m}}$ $(m\ge1)$ integration by parts gives $J_m=\frac1x-\frac mxJ_{m+1}$, so $J_1=\frac1x-\frac1{x^2}+\frac{2}{x^2}J_3$ and $J_3=\frac1x-\frac3xJ_4$. With Lemma~\ref{lem:abrep}(a),
\[
\fa(x)=1-\frac2x+(1-x)J_1=-\frac1{x^2}+\frac{2J_3}{x^2}-\frac{2J_3}{x}=-\frac3{x^2}+\frac{2J_3}{x^2}+\frac{6J_4}{x^2},
\]
and $|J_m|\le\int_0^\infty\frac{dt}{(1+t)^{m}}=\frac1{m-1}$ gives $|\fa(x)|\le(3+1+2)\frac{1}{|x|^2}$.

Let $\im x\le0$. For $\widetilde J_m=\int_{L_+}\e^{-xt}\frac{dt}{(1-t)^{m}}$ the same integration by parts (on $L_+$, $\re(xt)=r\re(x\e^{i\pi/4})>0$ for $r>0$, and $\e^{-xt}\to0$) gives $\widetilde J_m=\frac1x+\frac mx\widetilde J_{m+1}$. By Lemma~\ref{lem:abrep}(b),
\[
\fb(x)=1+\frac2x-(1+x)\widetilde J_1+\pi i(1+x)\e^{-x}=-\frac3{x^2}-\frac{2\widetilde J_3}{x^2}-\frac{6\widetilde J_4}{x^2}+\pi i(1+x)\e^{-x},
\]
and $|\widetilde J_m|\le\int_0^\infty\frac{dr}{|1-r\e^{i\pi/4}|^{m}}=\iota_m$, because $|1-r\e^{i\pi/4}|^2=r^2-\sqrt2\,r+1$. The case $\im x\ge0$ follows by conjugation.
The values of $\iota_3$ and $\iota_4$ are elementary integrals: with $s=r-\frac1{\sqrt2}$, $\iota_m=\int_{-1/\sqrt2}^\infty\frac{ds}{(s^2+\frac12)^{m/2}}$.
\end{proof}

\begin{lemma}\label{lem:Tbound}
Let $s_0>0$ and $\Omega(s_0)=\{z\ne0:\re(1/z)\ge s_0\}$, the closed disc $|z-\frac1{2s_0}|\le\frac1{2s_0}$ without the point $0$. There are constants $C_1,C_2,C_3$, depending only on $k$ and $s_0$, such that for all $h$ with $(h,k)=1$ and all $z\in\Omega(s_0)$ the series \eqref{eq:T} converges absolutely and
\[
|T_{h,k}(z)|\le C_1|z|^2+C_2+\frac{C_3}{|z|}.
\]
The series converges locally uniformly in $\re z>0$, so $T_{h,k}$ is analytic there; and $T_{k-h,k}(\bar z)=\overline{T_{h,k}(z)}$.
\end{lemma}
\begin{proof}
For $z\in\Omega(s_0)$ we have $\re x_N=\frac{4\pi^2N}{k^2}\re\frac1z\ge s_0'N$ with $s_0'=4\pi^2s_0/k^2$, and $|x_N|=\frac{4\pi^2N}{k^2|z|}$. By Lemma~\ref{lem:abbound} the $N$-th term of \eqref{eq:T} has modulus at most
\[
\frac{k}{2\pi^2}\sigma_{-2}(N)\Big[\frac{(6+C_{\fb})k^4|z|^2}{16\pi^4N^2}+\pi\Big(1+\frac{4\pi^2N}{k^2|z|}\Big)\e^{-s_0'N}\Big],
\]
and $\sigma_{-2}(N)\le\zeta(2)$; summing over $N$ gives the bound. Every compact subset of $\re z>0$ lies in some $\Omega(s_0)$, and $|z|$ is bounded above and below on it, so the convergence is uniform there.
The symmetry follows from Lemma~\ref{lem:abbound}, $\overline{x_N(z)}=x_N(\bar z)$, and the fact that $-\bar h$ is an inverse of $k-h$ modulo $k$.
\end{proof}

\section{The partial-fraction form of \texorpdfstring{$\log M$}{log M}}\label{sec:pf}
For $\nu\in\mathbb Z\setminus\{0\}$ let $\rho_\nu\in\{1,\dots,k\}$ with $\rho_\nu\equiv-\bar h\nu\pmod k$, and $\vartheta_\nu=\rho_\nu/k\in(0,1]$. For $\re z>0$ put
\begin{equation}\label{eq:R}
\xi=\frac{2\pi i}{k^2z},\qquad
R_{h,k}(z)=\frac{k}{4\pi^2}\sum_{\nu\ne0}\Big\{\frac{\psi(\vartheta_\nu)-\psi(\vartheta_\nu+\nu\xi)}{\nu^2}+\frac{\xi}{\nu}\,\psi'(\vartheta_\nu+\nu\xi)\Big\}.
\end{equation}
Note $\im\xi=\frac{2\pi}{k^2}\re\frac1z>0$, so $\im(\vartheta_\nu+\nu\xi)\ne0$ and all terms are defined.
If $k\nmid\nu$, then $\rho_{-\nu}=k-\rho_\nu$ and $\vartheta_{-\nu}=1-\vartheta_\nu$; if $k\mid\nu$, then $\vartheta_\nu=\vartheta_{-\nu}=1$.

\begin{lemma}\label{lem:pf}
For $\re z>0$,
\[
\Log M\big(e(\tfrac hk)\e^{-z}\big)=\sum_{r\ge1}\ \sum_{\substack{\nu\in\mathbb Z\\ \nu\equiv-hr\ (k)}}\frac{k^2}{r\,(krz+2\pi i\nu)^2},
\]
and the double series converges absolutely.
\end{lemma}
\begin{proof}
For $|q|<1$, $\Log M(q)=\sum_{m\ge1}m\sum_{r\ge1}q^{mr}/r=\sum_{r\ge1}\frac1r\frac{q^r}{(1-q^r)^2}$, absolutely convergent; this also shows $\Log M(q)=\sum_m\sigma_2(m)q^m/m$.
Put $q^r=\e^{-X}$ with $X=rz-2\pi ihr/k$, $\re X=r\re z>0$. Then $\e^{-X}/(1-\e^{-X})^2=1/(4\sinh^2(X/2))=\sum_{l\in\mathbb Z}\frac{1}{(X+2\pi il)^2}$,
by $\pi^2/\sin^2(\pi y)=\sum_l\frac{1}{(y+l)^2}$ with $y=X/(2\pi i)$. Since $X+2\pi il=(krz+2\pi i\nu)/k$ with $\nu=kl-hr$, this is the formula.
For the absolute convergence write $X=\sigma+it$ with $\sigma=r\re z$; then $\sum_l\frac{1}{|X+2\pi il|^2}=\frac{\sinh\sigma}{2\sigma(\cosh\sigma-\cos t)}\le\frac{\coth(\sigma/2)}{2\sigma}\le\frac1{2\sigma}+\frac1{\sigma^2}$,
and $\sum_r\frac1r\big(\frac1{2r\re z}+\frac1{r^2(\re z)^2}\big)<\infty$.
\end{proof}

\begin{proposition}\label{prop:digamma}
For $\re z>0$, the series \eqref{eq:R} converges absolutely, and
\[
\Log M\big(e(\tfrac hk)\e^{-z}\big)=\frac{\zeta(3)}{k^3z^2}+R_{h,k}(z).
\]
\end{proposition}
\begin{proof}
By absolute convergence the series of Lemma~\ref{lem:pf} may be summed over $\nu$ first. For $\nu=0$ the condition is $k\mid r$; with $r=kj$ these terms give
$\sum_{j\ge1}k^2/(kj\cdot k^4j^2z^2)=\zeta(3)/(k^3z^2)$. Fix $\nu\ne0$. Since $(h,k)=1$, the condition $\nu\equiv-hr$ means $r\equiv\rho_\nu\pmod k$, i.e.\ $r=\rho_\nu+kj$, $j\ge0$.
Since $2\pi i\nu/(kz)=k\nu\xi$ and $\xi^2=-4\pi^2/(k^4z^2)$, the partial-fraction decomposition in $r$ is
\[
\frac{k^2}{r\,(krz+2\pi i\nu)^2}=\frac{1}{z^2\,r\,(r+k\nu\xi)^2}=-\frac{k^2}{4\pi^2\nu^2}\Big(\frac1r-\frac1{r+k\nu\xi}\Big)+\frac{k^3\xi}{4\pi^2\nu}\,\frac1{(r+k\nu\xi)^2}.
\]
Both parts give absolutely convergent series over $r=\rho_\nu+kj$, and by $\psi(y)-\psi(x)=\sum_{j\ge0}\big(\frac1{j+x}-\frac1{j+y}\big)$ and $\psi'(y)=\sum_{j\ge0}\frac{1}{(j+y)^2}$,
\begin{gather*}
\sum_{j\ge0}\Big(\frac1{\rho_\nu+kj}-\frac1{\rho_\nu+kj+k\nu\xi}\Big)=\frac1k\big[\psi(\vartheta_\nu+\nu\xi)-\psi(\vartheta_\nu)\big],\\
\sum_{j\ge0}\frac1{(\rho_\nu+kj+k\nu\xi)^2}=\frac1{k^2}\,\psi'(\vartheta_\nu+\nu\xi).
\end{gather*}
This gives the $\nu$-th term of \eqref{eq:R}. The series \eqref{eq:R} converges absolutely because the double series does.
\end{proof}

\section{Proof of Theorem~\ref{thm:logM}}\label{sec:logM}

\begin{lemma}\label{lem:psirep}
Let $0\le x\le1$, $\re u>0$, and $f_x(t)=t\,\e^{-xt}/(1-\e^{-t})$ $(f_x(0)=1)$. Then
\[
\psi'(x+u)=\int_0^\infty\e^{-ut}f_x(t)\,dt,\qquad \psi(x+u)=\Log u+\int_0^\infty\e^{-ut}\,\frac{1-f_x(t)}{t}\,dt .
\]
\end{lemma}
\begin{proof}
For $\re\omega>0$, Gauss's integral $\psi(\omega)=\int_0^\infty\big(\frac{\e^{-t}}t-\frac{\e^{-\omega t}}{1-\e^{-t}}\big)dt$ \cite[\S5.9(ii)]{DLMF} and Frullani's integral $\Log u=\int_0^\infty\frac{\e^{-t}-\e^{-ut}}{t}dt$ give the second formula with $\omega=x+u$; the first follows by differentiation with respect to $u$.
\end{proof}

\begin{lemma}\label{lem:mittag}
For $0\le x\le1$ and $t\in\mathbb C\setminus\{2\pi ij:\ j\in\mathbb Z\setminus\{0\}\}$,
\[
f_x(t)=1-B_1(x)\,t+\sum_{j\ne0}\frac{\e^{-2\pi ijx}\,t^2}{2\pi ij\,(t-2\pi ij)},
\]
the series converging absolutely. For real $t\ge0$ the $j$-th term has modulus at most $t^2/(4\pi^2j^2)$.
\end{lemma}
\begin{proof}
Let $s_j=2\pi ij$. The function $f_x$ is meromorphic with simple poles at $s_j$, $j\ne0$, where $1-\e^{-s}$ has derivative $1$; the residue is $s_j\e^{-s_jx}$. Also $f_x(0)=1$ and $f_x'(0)=-B_1(x)$, from $f_x(t)=\sum_m(-1)^mB_m(x)t^m/m!$.
On the circles $|s|=(2l+1)\pi$, $l=1,2,\dots$, we have $|f_x(s)|\le C|s|$ with $C$ independent of $l$: for $\re s\ge0$ use $|\e^{-xs}|\le1$, for $\re s<0$ write $\e^{-xs}/(1-\e^{-s})=-\e^{(1-x)s}/(1-\e^{s})$, and $|1-\e^{\pm s}|$ is bounded below on these circles.
For fixed $t\ne0$, the residue theorem applied to $f_x(s)/(s^2(s-t))$ on these circles, $l\to\infty$, gives
\[
0=\frac{f_x(t)}{t^2}+\Big(\frac{B_1(x)}{t}-\frac1{t^2}\Big)+\sum_{j\ne0}\frac{\e^{-s_jx}}{s_j\,(s_j-t)}
\]
(the middle term is the residue at the double pole $s=0$). Multiplying by $t^2$ gives the formula, which is trivial for $t=0$. For $t\ge0$, $|t-s_j|\ge2\pi|j|$.
\end{proof}

\begin{lemma}\label{lem:laplace}
Let $\re u>0$, $j\in\mathbb Z\setminus\{0\}$, and $x=-2\pi ij\,u$. Then $x\notin(-\infty,0]$ and
\[
\int_0^\infty\frac{\e^{-ut}}{t-2\pi ij}\,dt=\e^{x}E_1(x).
\]
\end{lemma}
\begin{proof}
We have $\im x=-2\pi j\re u\ne0$. Both sides are analytic in $u$ on $\re u>0$; for the right side, $x$ stays in one of the open half-planes $\pm\im x>0$, on which $E_1$ is analytic.
Suppose in addition $\re x>0$. On the ray $t=-2\pi ij\,r$, $r\ge0$, we have $t-2\pi ij=-2\pi ij\,(1+r)$ and $ut=xr$, so the integral of $\e^{-ut}/(t-2\pi ij)$ along this ray is $\int_0^\infty\frac{\e^{-xr}}{1+r}\,dr=\e^xE_1(x)$ by Lemma~\ref{lem:abrep}(a).
The positive real axis may be turned into this ray: the sector between them (of angle $\pi/2$) does not contain the pole $t=2\pi ij$, which lies on the opposite ray, and in it $\re(ut)>0$, because $\arg(ut)$ lies between $\arg u$ and $\arg x$, both in $(-\frac\pi2,\frac\pi2)$.
The set of $u$ with $\re u>0$ and $\re x>0$ is open and non-empty, so the identity holds for all $\re u>0$.
\end{proof}

\begin{lemma}\label{lem:const}
Let $C_{h,k}^*=\frac k{12}\log\frac{k^2}{2\pi}+\frac{k}{4\pi^2}\sum_{m\ge1}\frac{\psi(\vartheta_m)+\psi(\vartheta_{-m})-2\log m+2}{m^2}$. Then $C^*_{h,k}=c_{h,k}$.
\end{lemma}
\begin{proof}
Gauss's digamma theorem \cite[\S5.4(ii)]{DLMF}, written symmetrically, states for $0<r<k$:
\[
\psi\Big(\frac rk\Big)=-\gamma-\log k-\frac\pi2\cot\frac{\pi r}{k}+\sum_{j=1}^{k-1}\cos\frac{2\pi jr}{k}\,\log\Big(2\sin\frac{\pi j}k\Big).
\]
For $k\nmid m$ we have $\vartheta_{-m}=1-\vartheta_m$ and $\vartheta_m=\rho_m/k$; adding the formula for $r=\rho_m$ and $r=k-\rho_m$,
\[
\psi(\vartheta_m)+\psi(\vartheta_{-m})=-2\gamma-2\log k+2\sum_{j=1}^{k-1}\cos\frac{2\pi j\bar hm}{k}\,\log\Big(2\sin\frac{\pi j}k\Big),
\]
since $\rho_m\equiv-\bar hm$. For $k\mid m$, $\vartheta_{\pm m}=1$ and the left side is $2\psi(1)=-2\gamma$; the right side has the same value, because $\sum_{j=1}^{k-1}\log(2\sin\frac{\pi j}k)=\log\prod_{j=1}^{k-1}2\sin\frac{\pi j}k=\log k$. So the identity holds for every $m\ge1$.
With $\sum_{m\ge1}\cos(2\pi mt)/m^2=\pi^2B_2(t-\lfloor t\rfloor)$ and $\sum_m\log m/m^2=-\zeta'(2)$,
\begin{multline*}
\sum_{m\ge1}\frac{\psi(\vartheta_m)+\psi(\vartheta_{-m})-2\log m+2}{m^2}\\
=\frac{\pi^2}3(1-\gamma-\log k)+2\zeta'(2)+2\pi^2\sum_{j=1}^{k-1}\log\Big(2\sin\frac{\pi j}k\Big)\,B_2\Big(\frac{j\bar h}{k}-\Big\lfloor\frac{j\bar h}{k}\Big\rfloor\Big).
\end{multline*}
Substituting $j\equiv bh\pmod k$ turns the last sum into $\sum_{b=1}^{k-1}B_2(b/k)\log|2\sin(\pi bh/k)|$.
Finally, the logarithmic derivative of the functional equation $\zeta(s)=2^s\pi^{s-1}\sin\frac{\pi s}2\,\Gamma(1-s)\zeta(1-s)$ at $s=-1$ gives
$\frac{\zeta'(-1)}{\zeta(-1)}=\log2\pi-\psi(2)-\frac{\zeta'(2)}{\zeta(2)}$; with $\zeta(-1)=-\frac1{12}$, $\psi(2)=1-\gamma$ and $\zeta(2)=\frac{\pi^2}6$ this is
$\zeta'(2)=\frac{\pi^2}6\big(\gamma+\log2\pi-1+12\zeta'(-1)\big)$. Hence
\begin{multline*}
C^*_{h,k}=\frac k{12}\big(2\log k-\log2\pi\big)+\frac k{12}(1-\gamma-\log k)+\frac k{12}(\gamma+\log2\pi-1)\\+k\zeta'(-1)+\frac k2\sum_{b=1}^{k-1}B_2\Big(\frac bk\Big)\log\Big|2\sin\frac{\pi bh}k\Big|,
\end{multline*}
which is $c_{h,k}$.
\end{proof}

\begin{proof}[Proof of Theorem~\ref{thm:logM}]
By Proposition~\ref{prop:digamma} we must show $R_{h,k}(z)=\frac k{12}\Log z+c_{h,k}+i\delta_{h,k}z+T_{h,k}(z)$.
Both sides are analytic in $\re z>0$ (the left side by Proposition~\ref{prop:digamma}, as a difference of analytic functions; the right side by Lemma~\ref{lem:Tbound}), so it suffices to prove this for $\im z>0$, which we assume from now on.
Then $\xi=2\pi i\bar z/(k^2|z|^2)$ has $\re\xi>0$ and $\im\xi>0$. Put $Q=\e^{2\pi i\xi}=\e^{-4\pi^2/(k^2z)}$, so that $|Q|<1$ and $Q^N=\e^{-x_N}$; note $\im x_N<0$.

\emph{Step 1: reflection of the terms $\nu<0$.} Let $m\ge1$ and $\omega=\vartheta_{-m}-m\xi$, so $\im\omega=-m\im\xi<0$. By $\psi(\omega)=\psi(1-\omega)-\pi\cot\pi\omega$ and $\psi'(\omega)=-\psi'(1-\omega)+\pi^2/\sin^2\pi\omega$, the term $\nu=-m$ of \eqref{eq:R} equals
\[
\frac{\psi(\vartheta_{-m})-\psi(1-\omega)}{m^2}+\frac{\xi}{m}\psi'(1-\omega)+\frac{\pi\cot\pi\omega}{m^2}-\frac{\xi}{m}\,\frac{\pi^2}{\sin^2\pi\omega}.
\]
With $q_\omega=\e^{-2\pi i\omega}$, $|q_\omega|<1$: $\pi\cot\pi\omega=\pi i\big(1+2\sum_{r\ge1}q_\omega^r\big)$ and $\pi^2/\sin^2\pi\omega=-4\pi^2\sum_{r\ge1}rq_\omega^r$. Since $\rho_{-m}\equiv\bar hm$, $q_\omega^r=e(-\bar hrm/k)\,Q^{rm}$.
With $N=rm$ and $4\pi^2\xi r/m=\frac{2\pi i}{m^2}x_N$, the last two terms of the display are
\[
\frac{\pi i}{m^2}\Big[1+2\sum_{r\ge1}e\Big(-\frac{\bar hN}k\Big)(1+x_N)\,Q^N\Big]\qquad(N=rm).
\]
Summing over $m$ (absolutely convergent, as $|Q|<1$) and multiplying by $\frac k{4\pi^2}$ gives $\frac{i\pi k}{24}+\Xi(z)$ with
\[
\Xi(z)=\frac{ik}{2\pi}\sum_{N\ge1}\sigma_{-2}(N)\,e\Big(-\frac{\bar hN}k\Big)(1+x_N)\,Q^N .
\]
Put $\vartheta^*_m=1-\vartheta_{-m}$. If $k\nmid m$ then $\vartheta^*_m=\vartheta_m$; if $k\mid m$ then $\vartheta_m=1$ and $\vartheta^*_m=0$. In both cases $1-\omega=\vartheta^*_m+u$ with $u=m\xi$, $\re u>0$, and therefore
\begin{equation}\label{eq:step1}
R_{h,k}(z)=\frac{i\pi k}{24}+\Xi(z)+\frac{k}{4\pi^2}\sum_{m\ge1}R_m,
\end{equation}
\[
R_m=\frac{\psi(\vartheta_m)+\psi(\vartheta_{-m})-\psi(\vartheta_m+u)-\psi(\vartheta^*_m+u)}{m^2}+\frac\xi m\big[\psi'(\vartheta_m+u)+\psi'(\vartheta^*_m+u)\big],
\]
where $\sum_mR_m$ converges absolutely, as the difference of two absolutely convergent series.

\emph{Step 2: Laplace integrals.} Let $\widehat f_m=f_{\vartheta_m}+f_{\vartheta^*_m}$; note $0\le\vartheta_m,\vartheta^*_m\le1$. By Lemma~\ref{lem:psirep},
\[
R_m=\frac{\psi(\vartheta_m)+\psi(\vartheta_{-m})-2\Log u}{m^2}+\int_0^\infty\e^{-ut}\Big[-\frac{2-\widehat f_m(t)}{m^2\,t}+\frac\xi m\widehat f_m(t)\Big]dt .
\]
Both $\vartheta_m$ and $\vartheta^*_m$ are $\equiv-\bar hm/k$ modulo $1$, so $\e^{-2\pi ij\vartheta_m}=\e^{-2\pi ij\vartheta^*_m}=e(\bar hjm/k)$, and Lemma~\ref{lem:mittag} gives, with $s_j=2\pi ij$,
\[
\widehat f_m(t)=2-b_mt+2\sum_{j\ne0}e\Big(\frac{\bar hjm}{k}\Big)\frac{t^2}{s_j\,(t-s_j)},\qquad b_m=B_1(\vartheta_m)+B_1(\vartheta^*_m)=-2\Big(\!\Big(\frac{\bar hm}{k}\Big)\!\Big);
\]
indeed $b_m=2(\vartheta_m-\frac12)=2((-\bar hm/k))$ if $k\nmid m$, and $b_m=\frac12-\frac12=0$ if $k\mid m$.
By the bound in Lemma~\ref{lem:mittag}, the $j$-series is dominated by $t^2\sum_{j\ne0}\frac{1}{4\pi^2j^2}$, so it may be integrated term by term against $\e^{-ut}$.

\emph{Step 3: the terms without $j$.} With $\int_0^\infty\e^{-ut}dt=\frac1u$, $\int_0^\infty t\,\e^{-ut}dt=\frac1{u^2}$ and $u=m\xi$, the part $2-b_mt$ of $\widehat f_m$ contributes
$-\frac{b_m}{m^2u}+\frac{2\xi}{mu}-\frac{b_m\xi}{mu^2}=\frac2{m^2}-\frac{2b_m}{m^3\xi}$.

\emph{Step 4: the terms with $j$.} Let $\mathcal L_j=\int_0^\infty\frac{\e^{-ut}}{t-s_j}\,dt=\e^{x}E_1(x)$ with $x=-s_ju$ (Lemma~\ref{lem:laplace}). Since $\frac{t}{t-s}=1+\frac{s}{t-s}$ and $\frac{t^2}{t-s}=t+s+\frac{s^2}{t-s}$, the $j$-th term contributes
\begin{multline*}
\frac{2\,e(\bar hjm/k)}{s_j}\Big[\frac1{m^2}\Big(\frac1u+s_j\mathcal L_j\Big)+\frac{u}{m^2}\Big(\frac1{u^2}+\frac{s_j}u+s_j^2\mathcal L_j\Big)\Big]\\
=\frac{2\,e(\bar hjm/k)}{m^2}\Big[\frac2{s_ju}+1+(1+s_ju)\mathcal L_j\Big]=\frac{2\,e(\bar hjm/k)}{m^2}\,\fa(x),
\end{multline*}
using $\frac\xi m=\frac u{m^2}$ and $s_ju=-x$. Here $x=-2\pi ijm\xi=4\pi^2jm/(k^2z)$: for $j>0$, $x=x_N$ with $N=jm$; for $j<0$, $x=-x_N$ with $N=|j|m$, and then $\fa(x)=\fb(x_N)-i\pi(1+x_N)\e^{-x_N}$ by Lemma~\ref{lem:abrep}(d), because $\im x_N<0$. Also $e(\bar hjm/k)=e(\pm\bar hN/k)$ for $\pm j>0$.

\emph{Step 5: summation.} By Lemma~\ref{lem:abbound} (for $j<0$ together with Lemma~\ref{lem:abrep}(d)) and $\re x_N=N\re x_1>0$, the double series $\sum_{m\ge1}\sum_{j\ne0}\frac{1}{m^2}|\fa(x)|$ converges, so we may collect the terms with the same $N=|j|m$; then $\sum_{m\mid N}\frac{1}{m^2}=\sigma_{-2}(N)$. The terms with $j$ give, after multiplication by $\frac{k}{4\pi^2}$,
\begin{multline*}
\frac{k}{2\pi^2}\sum_{N\ge1}\sigma_{-2}(N)\Big[e\Big(\frac{\bar hN}k\Big)\fa(x_N)+e\Big(-\frac{\bar hN}k\Big)\fb(x_N)\Big]\\
-\frac{ik}{2\pi}\sum_{N\ge1}\sigma_{-2}(N)\,e\Big(-\frac{\bar hN}k\Big)(1+x_N)\,Q^N=T_{h,k}(z)-\Xi(z).
\end{multline*}
The terms $-\frac{2b_m}{m^3\xi}$ of Step 3 give, with $\frac1\xi=\frac{k^2z}{2\pi i}$, $b_m=-2((\bar hm/k))$, and $\sum_{m\equiv r\,(k)}\frac{1}{m^3}=\frac{1}{k^3}\,\zeta(3,\frac rk)$,
\[
\frac{k}{4\pi^2}\sum_{m\ge1}\frac{4((\bar hm/k))\,k^2z}{2\pi i\,m^3}=-\frac{iz}{2\pi^3}\sum_{r=1}^{k-1}\Big(\!\Big(\frac{\bar hr}{k}\Big)\!\Big)\zeta\Big(3,\frac rk\Big)=i\delta_{h,k}z .
\]
In the remaining terms, $\Log u=\log m+\Log\xi$ (as $\re\xi>0$) and $\Log\xi=\log\frac{2\pi}{k^2}+\frac{i\pi}2-\Log z$ (as $\arg\xi=\frac\pi2-\arg z\in(0,\frac\pi2)$). Since $\sum_m\frac1{m^2}=\frac{\pi^2}6$, they give
\begin{multline*}
\frac{k}{4\pi^2}\sum_{m\ge1}\frac{\psi(\vartheta_m)+\psi(\vartheta_{-m})-2\log m+2}{m^2}-\frac k{12}\Log\xi\\
=C^*_{h,k}-\frac k{12}\log\frac{k^2}{2\pi}+\frac k{12}\Big(\log\frac{k^2}{2\pi}-\frac{i\pi}2+\Log z\Big)=c_{h,k}+\frac k{12}\Log z-\frac{i\pi k}{24}
\end{multline*}
by Lemma~\ref{lem:const}. Adding everything to \eqref{eq:step1}, the terms $\frac{i\pi k}{24}$ and $\Xi(z)$ cancel, and $R_{h,k}(z)=\frac k{12}\Log z+c_{h,k}+i\delta_{h,k}z+T_{h,k}(z)$.
\end{proof}

\section{Bounds for the digamma function}\label{sec:digamma}
For $\omega\in\mathbb C\setminus\mathbb R$ and $x\in[0,1]$ put $\cG(\omega,x)=-\re\psi(\omega)+\re\big[(\omega-x)\,\psi'(\omega)\big]$.
Let $\kappa_1=\tfrac12(\log2+\gamma-1)<0.13519$, $\kappa_2=\tfrac{\pi^2}8-1<0.23371$, $\kappa=\tfrac12+\kappa_1+\kappa_2<0.86889$.

\begin{lemma}\label{lem:binet}
For $\re\omega\ge\frac12$:\quad
{\rm(a)} $\big|\psi(\omega)-\Log\omega+\frac1{2\omega}\big|\le\dfrac{\kappa_1}{|\omega|}$;\qquad
{\rm(b)} $\big|\psi'(\omega)-\frac1\omega-\frac1{2\omega^2}\big|\le\dfrac{\kappa_2}{|\omega|^2}$.
\end{lemma}
\begin{proof}
For $\re\omega>0$, $\psi(\omega)=\Log\omega+\int_0^\infty\big(\frac1t-\frac1{1-\e^{-t}}\big)\e^{-t\omega}dt$ and $\psi'(\omega)=\int_0^\infty\frac{t\,\e^{-t\omega}}{1-\e^{-t}}dt$ \cite[\S5.9(ii), \S5.15]{DLMF}.

(a) Let $u_0(t)=\frac1{1-\e^{-t}}-\frac1t-\frac12$. Then $u_0(0^+)=0$, $u_0$ is bounded, and $u_0'(t)=\frac1{t^2}-\frac1{4\sinh^2(t/2)}\ge0$ because $2\sinh(t/2)\ge t$.
Hence $\psi(\omega)-\Log\omega+\frac1{2\omega}=-\int_0^\infty u_0(t)\e^{-t\omega}dt=-\frac1\omega\int_0^\infty u_0'(t)\e^{-t\omega}dt$, whose modulus is at most
$\frac1{|\omega|}\int_0^\infty u_0'(t)\e^{-t/2}dt=\frac1{2|\omega|}\int_0^\infty u_0(t)\e^{-t/2}dt=\frac1{2|\omega|}\big(\log\tfrac12-1-\psi(\tfrac12)\big)=\frac{\kappa_1}{|\omega|}$,
using the same identity at $\omega=\frac12$ and $\psi(\frac12)=-\gamma-2\log2$.

(b) Let $u_1(t)=t/(\e^t-1)$, so that $t/(1-\e^{-t})=t+u_1(t)$, $u_1(0)=1$, $u_1'(0)=-\frac12$, $u_1,u_1'\to0$ at infinity, and
$u_1''(t)=\e^t\,u_2(t)/(\e^t-1)^3\ge0$ with $u_2(t)=(t-2)\e^t+t+2$, since $u_2(0)=u_2'(0)=0$ and $u_2''(t)=t\,\e^t\ge0$. Two integrations by parts give
$\psi'(\omega)=\frac1{\omega^2}+\int_0^\infty u_1(t)\e^{-t\omega}dt=\frac1\omega+\frac1{2\omega^2}+\frac1{\omega^2}\int_0^\infty u_1''(t)\e^{-t\omega}dt$.
The modulus of the last integral is at most $\int_0^\infty u_1''(t)\e^{-t/2}dt$, and the same identity at $\omega=\frac12$ shows that this number is $\frac14\psi'(\frac12)-1=\frac{\pi^2}8-1=\kappa_2$.
\end{proof}

\begin{lemma}\label{lem:Gbound}
Let $\omega=\sigma+ib$ with $|b|\ge1$ and let $x\in[0,1]$. Put $g(b)=1-\log|b|+\kappa/|b|$.
\begin{itemize}
\item[\rm(a)] If $\sigma\ge\frac12$, then $\cG(\omega,x)\le1-\log|\omega|+\dfrac{\kappa}{|b|}\le g(b)$.
\item[\rm(b)] If $\sigma<\frac12$, then $\cG(\omega,x)\le1-\log|1-\omega|+\dfrac{\kappa}{|b|}+\dfrac{\pi}{2\sinh^2(\pi b)}+\dfrac{\pi^2\,|\omega-x|}{\sinh^2(\pi b)}$, and $1-\log|1-\omega|+\frac{\kappa}{|b|}\le g(b)$.
\end{itemize}
\end{lemma}
\begin{proof}
(a) Let $r=|\omega|\ge|b|\ge1$. By Lemma~\ref{lem:binet}(a), $-\re\psi(\omega)\le-\log r+\frac12\re\frac1\omega+\frac{\kappa_1}{r}$. By Lemma~\ref{lem:binet}(b),
$(\omega-x)\psi'(\omega)=1-\frac x\omega+\frac1{2\omega}-\frac x{2\omega^2}+(\omega-x)\frac{\theta}{\omega^2}$ with $|\theta|\le\kappa_2$, and $|\omega-x|\le r$ because $\sigma\ge\frac12$ and $0\le x\le1$ give $|\sigma-x|\le\sigma$. Therefore
\begin{equation}\label{eq:Gfirst}
\cG(\omega,x)\le1-\log r+(1-x)\re\frac1\omega+\frac{x}{2r^2}+\frac{\kappa_1+\kappa_2}{r}.
\end{equation}
Now $0<\re\frac1\omega=\frac{\sigma}{\sigma^2+b^2}\le\frac1{2|b|}$ and $\frac1{2r^2}\le\frac1{2|b|}$, so $(1-x)\re\frac1\omega+\frac x{2r^2}\le\frac1{2|b|}$; also $(\kappa_1+\kappa_2)/r\le(\kappa_1+\kappa_2)/|b|$ and $\log r\ge\log|b|$.

(b) From $\psi(1-\omega)-\psi(\omega)=\pi\cot\pi\omega$ and its derivative $\psi'(\omega)+\psi'(1-\omega)=\pi^2/\sin^2\pi\omega$,
\[
\cG(\omega,x)=\cG(1-\omega,1-x)+\re\big[\pi\cot\pi\omega\big]+\re\Big[\frac{(\omega-x)\pi^2}{\sin^2\pi\omega}\Big].
\]
Here $\re(1-\omega)>\frac12$, $|\im(1-\omega)|=|b|$, $1-x\in[0,1]$, so (a) applies to the first term (with $|1-\omega|\ge|b|$). Moreover
$\cot\pi(\sigma+ib)=\frac{\sin2\pi\sigma-i\sinh2\pi b}{\cosh2\pi b-\cos2\pi\sigma}$ gives $|\re\cot\pi\omega|\le\frac1{\cosh2\pi b-1}=\frac1{2\sinh^2\pi b}$, and $|\sin\pi\omega|^2=\sin^2\pi\sigma+\sinh^2\pi b\ge\sinh^2\pi b$.
\end{proof}
Numerically $g(1)<1.868882$, $g(2)<0.741294$, $g(3)<0.191016$, and $g(b)<0$ for $|b|\ge4$ ($g$ decreases in $|b|$, and $g(4)<-0.169$).

\begin{lemma}\label{lem:arith}
$\displaystyle\sum_{\nu\ne0}\frac{\psi(\vartheta_\nu)}{\nu^2}\le-\frac{\pi^2}{3}\Big[\gamma+2\log2\Big(1-\frac1{k^2}\Big)\Big]$.
\end{lemma}
\begin{proof}
Pair $\nu$ with $-\nu$. If $k\mid\nu$ then $\vartheta_\nu=\vartheta_{-\nu}=1$ and $\psi(1)=-\gamma$. If $k\nmid\nu$ then $\vartheta_{-\nu}=1-\vartheta_\nu$, and since $\psi$ is concave on $(0,\infty)$
($\psi''<0$), $\psi(x)+\psi(1-x)\le2\psi(\frac12)=-2\gamma-4\log2$ for $0<x<1$. With $\sum_{\nu\ge1,\,k\mid\nu}\frac{1}{\nu^2}=\frac{\pi^2}{6k^2}$ the claim follows.
\end{proof}

\section{The uniform bound on the Ford circles}\label{sec:ford}
Let $C_{h,k}$ be the circle $|z-\pi/k^2|=\pi/k^2$; it is the image of the Ford circle $|\tau-(h/k+i/2k^2)|=1/2k^2$ \cite{Ford}, \cite[\S5.5]{Apostol} under $\tau\mapsto z=-2\pi i(\tau-h/k)$, and $C_{h,k}\setminus\{0\}=\{z:\re(1/z)=k^2/2\pi\}$.

\begin{proposition}\label{prop:uniform}
For $(h,k)=1$ and $z\in C_{h,k}\setminus\{0\}$,
\[
\log\big|M\big(e(\tfrac hk)\e^{-z}\big)\big|\le k\Big(-0.02367+\frac{0.11553}{k^2}\Big).
\]
Hence $|M|\le\e^{1/10}$ on $C_{h,k}\setminus\{0\}$ for $k=1,2$, and $|M|\le\e^{-k/100}$ for $k\ge3$.
\end{proposition}
\begin{proof}
Write $1/z=\frac{k^2}{2\pi}(1+i\tau)$, $\tau\in\mathbb R$. Then $\xi=i-\tau$,
$\re(1/z^2)=\frac{k^4}{4\pi^2}(1-\tau^2)$, and $\omega_\nu:=\vartheta_\nu+\nu\xi$ has $\im\omega_\nu=\nu$ and $|\omega_\nu-\vartheta_\nu|=|\nu|\sqrt{1+\tau^2}$.
Since $\xi/\nu=(\omega_\nu-\vartheta_\nu)/\nu^2$, Proposition~\ref{prop:digamma} gives
\[
\log|M|=\frac{k}{4\pi^2}\Big[\zeta(3)(1-\tau^2)+\sum_{\nu\ne0}\frac{\psi(\vartheta_\nu)}{\nu^2}+\Theta\Big],\qquad \Theta=\sum_{\nu\ne0}\frac{\cG(\omega_\nu,\vartheta_\nu)}{\nu^2}.
\]
By Lemma~\ref{lem:Gbound}, $\cG(\omega_\nu,\vartheta_\nu)\le g(\nu)+\Delta_\nu$ with $\Delta_\nu=\frac{\pi}{2\sinh^2\pi\nu}+\frac{\pi^2|\nu|\sqrt{1+\tau^2}}{\sinh^2\pi\nu}$. Dropping the negative numbers $g(\nu)$, $|\nu|\ge4$, we get
$\sum_{\nu\ne0}\frac{g(\nu)}{\nu^2}\le2\big(g(1)+\frac{g(2)}4+\frac{g(3)}9\big)<4.15086$.
Since $\sinh\pi\nu\ge\e^{\pi(\nu-1)}\sinh\pi$ for $\nu\ge1$, we have $\sum_{\nu\ge1}\frac{1}{\sinh^2\pi\nu}\le\frac{1}{(1-\e^{-2\pi})\sinh^2\pi}<0.0075118$, hence
\[
\sum_{\nu\ne0}\frac{\Delta_\nu}{\nu^2}\le2\cdot0.0075118\,\Big(\frac\pi2+\pi^2\sqrt{1+\tau^2}\Big)<0.02360+0.14828\sqrt{1+\tau^2}\le0.17188+0.07414\,\tau^2 .
\]
As $\zeta(3)>0.07414$, the terms in $\tau^2$ have a negative total, and
$\zeta(3)(1-\tau^2)+\Theta<1.20206+4.15086+0.17188=5.52480$. With Lemma~\ref{lem:arith},
\[
\log|M|\le\frac{k}{4\pi^2}\Big[5.52480-\frac{\pi^2}{3}\Big(\gamma+2\log2\Big(1-\frac1{k^2}\Big)\Big)\Big]
=k\Big[\frac{5.52480}{4\pi^2}-\frac{\gamma}{12}-\frac{\log2}{6}\Big(1-\frac1{k^2}\Big)\Big],
\]
and $5.52480/4\pi^2<0.139945$, $\gamma/12>0.048101$, $0.115524<\log2/6<0.11553$; this gives $\log|M|\le k\,(-0.02368+0.11553/k^2)$.
For $k=1$ and $k=2$ the bound of the proposition is $0.0919$ and $0.0105$ at most; for $k\ge3$, $0.11553/k\le0.012837\,k$, so $\log|M|\le-0.0108\,k$.
\end{proof}

\section{Proof of Theorem~\ref{thm:main} and Corollary~\ref{cor:series}}\label{sec:proofmain}

\begin{proposition}\label{prop:ford}
For every integer $n\ge1$,
\[
\PL(n)=\sum_{k=1}^{\infty}\ \sum_{\substack{0\le h<k\\(h,k)=1}}\e^{-2\pi inh/k}\,I_{h,k}(n),\qquad
I_{h,k}(n)=\frac1{2\pi i}\oint_{C_{h,k}}M\big(e(\tfrac hk)\e^{-z}\big)\e^{nz}\,dz,
\]
where $C_{h,k}$ is positively oriented and the integrand is bounded and continuous on $C_{h,k}\setminus\{0\}$. The series converges absolutely, and the sum of the terms with $k>K$ is bounded by \eqref{eq:rem}.
\end{proposition}
\begin{proof}
\emph{Step 1: Cauchy's formula on Rademacher's path.} The function $\tau\mapsto M(\e^{2\pi i\tau})$ is analytic and $1$-periodic in $\im\tau>0$, so
$\PL(n)=\int_{i}^{i+1}M(\e^{2\pi i\tau})\e^{-2\pi in\tau}d\tau$ along any path from $i$ to $i+1$ in the upper half-plane. For $L\ge1$ take Rademacher's path $\mathcal P(L)$ \cite{Rademacher43}, \cite[\S5.6]{Apostol}:
for the Farey fractions $h/k$ of order $L$ in $[0,1]$ it runs along the upper arcs of the Ford circles $|\tau-(h/k+i/2k^2)|=1/2k^2$ between the points of tangency
with the two neighbouring circles (for $0/1$ and $1/1$ only the halves over $[0,1]$ are used; by periodicity they combine to the full upper arc of $0/1$).
On the circle of $h/k$ substitute $\tau=h/k+iz/2\pi$, so $\e^{2\pi i\tau}=e(h/k)\e^{-z}$ and $d\tau=\frac{i}{2\pi}dz$. This maps the Ford circle onto $C_{h,k}$ and $h/k$ to $z=0$, and the upper arc, traversed from left to right (clockwise), to the arc
$C_{h,k}(L)$ of $C_{h,k}$ not containing $0$, traversed clockwise. Reversing the orientation turns the factor $\frac{i}{2\pi}$ into $\frac1{2\pi i}$, so
\[
\PL(n)=\sum_{k\le L}\ \sum_{\substack{0\le h<k\\(h,k)=1}}\e^{-2\pi inh/k}\,\frac1{2\pi i}\int_{C_{h,k}(L)}M\big(e(\tfrac hk)\e^{-z}\big)\e^{nz}dz ,
\]
with $C_{h,k}(L)$ positively oriented.

\emph{Step 2: completing the circles.} By Proposition~\ref{prop:uniform}, $|M(e(\frac hk)\e^{-z})|\le2\e^{-k/100}$ on $C_{h,k}\setminus\{0\}$ for every $k\ge1$; also $\re z\le2\pi/k^2$ there, so $|\e^{nz}|\le\e^{2\pi n/k^2}$.
Thus the integrand is bounded and continuous on $C_{h,k}\setminus\{0\}$, and since $C_{h,k}$ has length $2\pi^2/k^2$,
\begin{equation}\label{eq:Ibound}
|I_{h,k}(n)|\le\frac{\pi}{k^2}\,\sup_{C_{h,k}\setminus\{0\}}|M|\cdot\e^{2\pi n/k^2}\le\frac{2\pi}{k^2}\,\e^{-k/100}\,\e^{2\pi n/k^2}.
\end{equation}
The difference between $C_{h,k}$ and $C_{h,k}(L)$ consists of two arcs joining $0$ to the images of the points of tangency. If $h_1/k_1$ is a neighbour of $h/k$ in the Farey sequence of order $L$,
the point of tangency $\alpha$ of the two Ford circles satisfies $|\alpha-h/k|=1/(k\sqrt{k^2+k_1^2})\le\sqrt2/(k(k+k_1))\le\sqrt2/(k(L+1))$ \cite[\S5.6]{Apostol}, because $k+k_1\ge L+1$.
Each of the two arcs is less than a semicircle, so its length is at most $\frac\pi2$ times its chord; in the variable $z$ lengths are multiplied by $2\pi$.
Hence the two arcs have total length at most $2\pi^2\sqrt2/(k(L+1))$, and, since there are at most $k$ values of $h$ for each $k$,
\begin{multline*}
\Big|\PL(n)-\sum_{k\le L}\ \sum_{\substack{0\le h<k\\(h,k)=1}}\e^{-2\pi inh/k}I_{h,k}(n)\Big|
\le\sum_{k\le L}k\cdot\frac{1}{2\pi}\cdot\frac{2\pi^2\sqrt2}{k(L+1)}\cdot2\,\e^{-k/100}\,\e^{2\pi n/k^2}\\
\le\frac{2\sqrt2\,\pi\,\e^{2\pi n}}{L+1}\sum_{k\ge1}\e^{-k/100},
\end{multline*}
which tends to $0$ as $L\to\infty$.

\emph{Step 3: convergence and remainder.} By \eqref{eq:Ibound}, $\sum_k\sum_h|I_{h,k}(n)|\le\sum_k\frac{2\pi}{k}\,\e^{-k/100}\,\e^{2\pi n/k^2}<\infty$, so the series converges absolutely and by Step 2 its sum is $\PL(n)$.
By the first inequality in \eqref{eq:Ibound} and Proposition~\ref{prop:uniform}, $\sum_h|I_{h,k}(n)|\le\frac\pi k\exp(-0.02367\,k+0.11553/k+2\pi n/k^2)$. For $k\ge K+1$ replace $1/k$ and $1/k^2$ by $1/(K+1)$ and $1/(K+1)^2$ in the positive terms;
then $\sum_{k\ge K+1}\e^{-0.02367k}=\e^{-0.02367(K+1)}/(1-\e^{-0.02367})<42.76\,\e^{-0.02367(K+1)}$, and $42.76\,\pi<135$.
\end{proof}

\begin{proof}[Proof of Theorem~\ref{thm:main}]
\emph{The integrand.} By Theorem~\ref{thm:logM}, for $\re z>0$,
\begin{equation}\label{eq:integrand}
M\big(e(\tfrac hk)\e^{-z}\big)\e^{nz}=\e^{c_{h,k}}\,z^{\mu}\exp\Big(\frac{a}{z^2}+(n+i\delta_{h,k})z+T_{h,k}(z)\Big)=:\e^{c_{h,k}}H_{h,k}(z).
\end{equation}
Hence $I_{h,k}(n)=\e^{c_{h,k}}\frac1{2\pi i}\oint_{C_{h,k}}H_{h,k}(z)\,dz$, and Proposition~\ref{prop:ford} gives \eqref{eq:main} with $\rho_{h,k}=\pi/k^2$, together with the absolute convergence and the bound \eqref{eq:rem}.

\emph{Behaviour at $0$.} Let $0<s_0\le s_1$, and let $z\in\Omega(s_0)$ with $\re(1/z)\le s_1$. Put $u=1/z=\sigma+it$, so $s_0\le\sigma\le s_1$. Then $|\e^{a/z^2}|=\e^{a(\sigma^2-t^2)}$, $|\e^{(n+i\delta_{h,k})z}|\le\e^{(n+|\delta_{h,k}|)|z|}$ and, by Lemma~\ref{lem:Tbound}, $|\e^{T_{h,k}(z)}|\le\exp(C_1|z|^2+C_2+C_3|u|)$. Since $|u|\le s_1+|t|$ and $|z|\le1/s_0$,
\begin{equation}\label{eq:Hbound}
|H_{h,k}(z)|\le\frac{C_4}{|u|^{\mu}}\exp\big(-at^2+C_3|t|\big)\qquad(u=1/z=\sigma+it,\ s_0\le\sigma\le s_1),
\end{equation}
with $C_4$ depending on $k,n,s_0,s_1$. So $H_{h,k}(z)\to0$ as $z\to0$ with $s_0\le\re(1/z)\le s_1$, in particular along each circle $|z-\rho|=\rho$, on which $\re(1/z)=1/(2\rho)$.

\emph{Independence of $\rho$.} Let $0<\rho<\rho'$. In the variable $u=1/z$ the circles $|z-\rho|=\rho$ and $|z-\rho'|=\rho'$ are the lines $\re u=1/(2\rho)$ and $\re u=1/(2\rho')$. The positive orientation of a circle corresponds to the downward direction on its line, and $dz=-du/u^2$, so
\[
\frac1{2\pi i}\oint_{|z-\rho|=\rho}H_{h,k}(z)\,dz=\frac1{2\pi i}\int_{\frac1{2\rho}-i\infty}^{\frac1{2\rho}+i\infty}H_{h,k}\Big(\frac1u\Big)\,\frac{du}{u^2},
\]
and likewise for $\rho'$. The function $H_{h,k}(1/u)/u^2$ is analytic in the strip $\frac1{2\rho'}\le\re u\le\frac1{2\rho}$; by \eqref{eq:Hbound} it tends to $0$ as $|\im u|\to\infty$, uniformly in the strip, and it is integrable on the two lines. By Cauchy's theorem on the rectangles $|\im u|\le Y$, $Y\to\infty$, the two integrals coincide. Hence the integrals in \eqref{eq:main} do not depend on $\rho$.

\emph{Conjugation.} The inverse of $k-h$ modulo $k$ is $-\bar h$; hence $c_{k-h,k}=c_{h,k}$, $\delta_{k-h,k}=-\delta_{h,k}$, and $T_{k-h,k}(\bar z)=\overline{T_{h,k}(z)}$ by Lemma~\ref{lem:Tbound}. Thus $H_{k-h,k}(\bar z)=\overline{H_{h,k}(z)}$, and since the circle is symmetric about the real axis, the term of $k-h$ in \eqref{eq:main} is the complex conjugate of the term of $h$.
\end{proof}

\begin{lemma}[Wright's integral]\label{lem:wright}
Let $\lambda\in\mathbb R$, $v\in\mathbb C$ and $\rho>0$. Then
\[
\frac1{2\pi i}\oint_{|z-\rho|=\rho}z^\lambda\,\e^{a/z^2+vz}\,dz=\frac12\sum_{j\ge0}\frac{v^j\,a^{(\lambda+j+1)/2}}{j!\,\Gamma\big(\frac{\lambda+j+3}2\big)}=F_\lambda(v).
\]
\end{lemma}
\begin{proof}
Put $u=1/z$. As in the preceding proof, the integral equals
$\frac1{2\pi i}\int_{c_0-i\infty}^{c_0+i\infty}\e^{au^2+v/u}\,\frac{du}{u^{\lambda+2}}$ with $c_0=1/(2\rho)$. On this line $|\e^{au^2}|=\e^{a(c_0^2-t^2)}$ for $u=c_0+it$, and $|u|\ge c_0$, so $\e^{v/u}=\sum_j\frac{v^j}{j!\,u^j}$ may be integrated term by term.
For real $s$ substitute $y=au^2$: the line becomes a Hankel contour (from $-\infty$ below the negative real axis, around $0$, back to $-\infty$ above it), and $\frac{du}{u^{s}}=\frac{a^{(s-1)/2}}{2}\,\frac{dy}{y^{(s+1)/2}}$. By Hankel's formula $\frac1{\Gamma(\sigma)}=\frac1{2\pi i}\int_{\rm Ha}\frac{\e^y}{y^{\sigma}}\,dy$ \cite[\S5.9(i)]{DLMF},
$\frac1{2\pi i}\int_{c_0-i\infty}^{c_0+i\infty}\frac{\e^{au^2}}{u^{s}}\,du=\frac{a^{(s-1)/2}}{2\,\Gamma(\frac{s+1}2)}$. With $s=\lambda+2+j$ this gives the series.
\end{proof}

\begin{proof}[Proof of Corollary~\ref{cor:series}]
On the circle $|z-\rho|=\rho$ we have $|T_{h,k}(z)|\le C_1|z|^2+C_2+C_3|u|$ with $u=1/z$ (Lemma~\ref{lem:Tbound}), so $\sum_r\big|z^\mu\e^{a/z^2+(n+i\delta_{h,k})z}\big|\,|T_{h,k}(z)|^r/r!$ is bounded by the right side of \eqref{eq:Hbound}, which is integrable. Hence $\exp T_{h,k}=\sum_rT_{h,k}^r/r!$ may be integrated term by term in \eqref{eq:main}, and the term $r=0$ is $F_{k/12}(n+i\delta_{h,k})$ by Lemma~\ref{lem:wright}.
\end{proof}

\section{The Wright-function series: proof of Theorem~\ref{thm:real}}\label{sec:wright}
Fix a fraction $h/k$ and $n\ge1$, and put
\[
\Phi(z)=M\big(e(\tfrac hk)\e^{-z}\big)\,\e^{-a/z^2}\,\frac{1}{z^{\mu}}=\e^{c_{h,k}}\exp\big(i\delta_{h,k}z+T_{h,k}(z)\big)\qquad(\re z>0),
\]
by Theorem~\ref{thm:logM}. $\Phi$ is analytic in $\re z>0$, and the integrand of $I_{h,k}(n)$ in Proposition~\ref{prop:ford} is $z^\mu\e^{a/z^2+nz}\Phi(z)$.
Let $\Omega_k=\Omega(k^2/2\pi)$ be the closed disc bounded by $C_{h,k}$, without the point $0$ (see Lemma~\ref{lem:Tbound}), and let $\eta(z)=\frac{2\pi}{k^2}\re\frac1z$ $(=\im\xi)$, so that $\Omega_k=\{z:\eta(z)\ge1\}$.

\begin{proposition}\label{prop:disc}
For $\re z>0$,
\[
\log|\Phi(z)|\le\frac k{12}\log\frac{k^2}{2\pi}+D_1k+\frac{0.1156}{k}+\frac{D_2k+D_3/(k|z|)}{\sinh^2(\pi\eta(z))}
\]
holds with the general triple $(D_1,D_2,D_3)=(0.192,\ 0.0862,\ 3.777)$. If $\eta(z)\ge1$, it also holds with the sharper triple
$(D_1,D_2,D_3)=(-0.0171,\ 0.0798,\ 3.148)$.
\end{proposition}
\begin{proof}
Let $\eta=\eta(z)$ and $\omega_\nu=\vartheta_\nu+\nu\xi$. Then $\im\omega_\nu=\nu\eta$, $|\omega_\nu-\vartheta_\nu|=|\nu||\xi|$ and $|\xi|=2\pi/(k^2|z|)$.
As in the proof of Proposition~\ref{prop:uniform}, $\re R_{h,k}(z)=\frac{k}{4\pi^2}\big[\sum_{\nu\ne0}\frac{\psi(\vartheta_\nu)}{\nu^2}+\Theta\big]$ with $\Theta=\sum_{\nu\ne0}\frac{\cG(\omega_\nu,\vartheta_\nu)}{\nu^2}$; moreover $\log|\Phi|=\re R_{h,k}-\mu\log|z|$ (Proposition~\ref{prop:digamma}),
$\frac{k}{4\pi^2}\cdot\frac{\pi^2}3=\mu$ and $-\mu\log|\xi|=\mu\log|z|+\frac k{12}\log\frac{k^2}{2\pi}$. We use $\sum_{\nu\ne0}\frac{1}{\nu^2}=\frac{\pi^2}3$ and $\sum_{\nu\ne0}\frac{\log|\nu|}{\nu^2}=-2\zeta'(2)>1.87509$.

(i) \emph{The case $\eta\ge1$.} Then $|\im\omega_\nu|\ge|\nu|\ge1$ and Lemma~\ref{lem:Gbound} applies. Both $|\omega_\nu|$ and $|1-\omega_\nu|$ are $\ge|\nu||\xi|-1$ and $\ge|\im\omega_\nu|\ge1$, hence $\ge\frac12|\nu||\xi|$. So
\[
\cG(\omega_\nu,\vartheta_\nu)\le1+\log2-\log|\nu|-\log|\xi|+\frac{\kappa}{|\nu|}+\Delta_\nu,\qquad\Delta_\nu=\frac{\pi}{2\sinh^2\pi\nu\eta}+\frac{\pi^2|\nu||\xi|}{\sinh^2\pi\nu\eta}.
\]
By $\sinh(x+y)\ge\e^y\sinh x$ $(x,y\ge0)$, $\sinh\pi\nu\eta\ge\e^{\pi(\nu-1)}\sinh\pi\eta$ for $\nu\ge1$, and $\sum_{\nu\ge1}\e^{-2\pi(\nu-1)}<1.0019$, so
$\sum_{\nu\ne0}\frac{\Delta_\nu}{\nu^2}<(3.1476+19.7768\,|\xi|)/\sinh^2\pi\eta$. With $\sum_{\nu\ne0}\frac{1}{|\nu|^3}=2\zeta(3)$,
\begin{multline*}
\Theta<\tfrac{\pi^2}3(1+\log2)-1.87509+2\kappa\zeta(3)-\tfrac{\pi^2}3\log|\xi|+\frac{3.1476+19.7768\,|\xi|}{\sinh^2\pi\eta}\\
<5.7841-\tfrac{\pi^2}3\log|\xi|+\frac{3.1476+19.7768\,|\xi|}{\sinh^2\pi\eta}.
\end{multline*}
With Lemma~\ref{lem:arith},
\[
\log|\Phi(z)|\le\frac k{12}\log\frac{k^2}{2\pi}+k\Big[\frac{5.7841}{4\pi^2}-\frac\gamma{12}-\frac{\log2}6\Big(1-\frac1{k^2}\Big)\Big]+\frac{k}{4\pi^2}\cdot\frac{3.1476+19.7768\,|\xi|}{\sinh^2\pi\eta},
\]
and $5.7841/4\pi^2<0.14652$, $0.14652-0.048101-0.115524<-0.0171$, $\frac{\log2}{6k}<\frac{0.1156}k$, $3.1476/4\pi^2<0.0798$, and $\frac{k}{4\pi^2}\cdot19.7768\,|\xi|=\frac{19.7768}{2\pi}\cdot\frac1{k|z|}<\frac{3.148}{k|z|}$.

(ii) \emph{The general case.} Let $\kappa'=1+\kappa_1+\kappa_2<1.36889$, and let $\omega=\sigma+ib$, $b\ne0$, $x\in[0,1]$. If $\sigma\ge\frac12$, the inequality \eqref{eq:Gfirst} holds without the assumption $|b|\ge1$;
with $r=|\omega|\ge\frac12$ we get $\re\frac1\omega\le\frac1r$ and $\frac1{2r^2}\le\frac1r$, so $\cG(\omega,x)\le1-\log|\omega|+\kappa'/|\omega|$. If $\sigma<\frac12$, the reflection identity in the proof of Lemma~\ref{lem:Gbound}(b) gives
$\cG(\omega,x)\le1-\log|1-\omega|+\kappa'/|1-\omega|+\frac{\pi}{2\sinh^2\pi b}+\frac{\pi^2|\omega-x|}{\sinh^2\pi b}$. Let $m_\nu=|\omega_\nu|$ if $\re\omega_\nu\ge\frac12$ and $m_\nu=|1-\omega_\nu|$ otherwise. Then $m_\nu\ge\frac12$ and $m_\nu\ge|\nu||\xi|-1$.
Since $m\mapsto-\log m+\kappa'/m$ decreases, $-\log m_\nu+\kappa'/m_\nu\le-\log(|\nu||\xi|)+\log3+2\kappa'$ (if $|\nu||\xi|\ge\frac32$ use $m_\nu\ge\frac13|\nu||\xi|$; otherwise $m_\nu\ge\frac12$). Hence
$\cG(\omega_\nu,\vartheta_\nu)\le1+\log3+2\kappa'-\log|\nu|-\log|\xi|+\Delta_\nu$ with $\Delta_\nu$ as in (i).
By $\sinh\nu y\ge\nu\sinh y$ $(\nu\ge1,\ y>0)$, $\sum_{\nu\ne0}\frac{\Delta_\nu}{\nu^2}\le(\pi\zeta(4)+2\pi^2\zeta(3)|\xi|)/\sinh^2\pi\eta<(3.4003+23.7277\,|\xi|)/\sinh^2\pi\eta$, and $\frac{\pi^2}3(1+\log3+2\kappa')-1.87509<14.0361$. The proof is completed as in (i), with
$14.0361/4\pi^2<0.35554$, $0.35554-0.048101-0.115524<0.192$, $3.4003/4\pi^2<0.0862$ and $\frac{23.7277}{2\pi}<3.777$.
\end{proof}

\begin{corollary}\label{cor:disc}
For $z\in\Omega_k$, $|\Phi(z)|\le U_k\,\e^{V_k/|z|}$ with $U_k=\big(\tfrac{k^2}{2\pi}\big)^{k/12}\exp\big(-0.0165\,k+\tfrac{0.1156}{k}\big)$ and $V_k=0.0237/k$.
\end{corollary}
\begin{proof}
On $\Omega_k$, $\eta(z)\ge1$ and $\sinh^2\pi\eta\ge\sinh^2\pi>133.37$; and $0.0798/133.37<0.0006$, $3.148/133.37<0.0237$.
\end{proof}

\begin{lemma}\label{lem:circles}
Let $z_c>0$, $\eta_c=\pi/(k^2z_c)$ and $0<\varrho<1$. Let $(D_1,D_2,D_3)$ be the sharper triple of Proposition~\ref{prop:disc} if $\eta_c\ge1$ and the general triple otherwise, and put
\[
U^*=\Big(\frac{k^2}{2\pi}\Big)^{k/12}\exp\Big(D_1k+\frac{0.1156}k+\frac{D_2k}{\sinh^2\pi\eta_c}\Big),\qquad V^*=\frac{D_3}{2\pi\sqrt{\e z_c}\,\sinh^2\pi\eta_c}.
\]
Then $|\Phi(z)|\le U^*\exp\big(V^*/\sqrt{1-\varrho}\big)$ for $|z-z_c|=\varrho z_c$.
\end{lemma}
\begin{proof}
Write $z=z_c(1+\varrho\e^{i\phi})$ and $s=|z|^2/z_c^2=1+\varrho^2+2\varrho\cos\phi$. Then $\re\frac1z=\frac{s+1-\varrho^2}{2z_cs}$, so
$\eta(z)=\eta_c\big(1+\frac{1-\varrho^2}{s}\big)\ge\eta_c$; in particular $\eta(z)\ge1$ if $\eta_c\ge1$, and Proposition~\ref{prop:disc} holds with the chosen triple.
By $\sinh(x+y)\ge\e^y\sinh x$, $\sinh^2\pi\eta(z)\ge\sinh^2(\pi\eta_c)\exp(2\pi\eta_c(1-\varrho^2)/s)$. Hence, with $|z|=z_c\sqrt s$ and $t=2\pi\eta_c(1-\varrho^2)$,
\[
\frac{D_2k+D_3/(k|z|)}{\sinh^2\pi\eta(z)}\le\frac{D_2k}{\sinh^2\pi\eta_c}+\frac{D_3}{kz_c\sinh^2\pi\eta_c}\cdot\frac{\e^{-t/s}}{\sqrt s}.
\]
Now $\max_{s>0}\frac{\e^{-t/s}}{\sqrt s}=\frac{1}{\sqrt{2\e t}}\le\frac{1}{\sqrt{4\pi\e\,\eta_c(1-\varrho)}}$, and $kz_c\sqrt{4\pi\e\,\eta_c}=2\pi\sqrt{\e z_c}$.
\end{proof}

\begin{theorem}\label{thm:inner}
Let $z_c>0$, let $\Phi(z_c(1+w))=\sum_{p\ge0}\Phi_pw^p$ $(|w|<1)$ be the Taylor expansion of $\Phi$ at $z_c$, let $U^*,V^*$ be as in Lemma~\ref{lem:circles}, and, with $F_\lambda$ as in Corollary~\ref{cor:series}, put
\[
G_p=\sum_{q=0}^{p}(-1)^{p-q}\binom pq\frac{1}{z_c^{q}}\,F_{\mu+q}(n)\qquad(p\ge0).
\]
Then $I_{h,k}(n)=\sum_{p\ge0}\Phi_pG_p$, the series converging absolutely. Moreover, with $a_c=a/z_c^2$ and $\Lambda=nz_c$, for every $P\ge0$ and $\frac{\sqrt3}2<\varrho<1$,
\[
\begin{aligned}\Big|I_{h,k}(n)-\sum_{p<P}\Phi_pG_p\Big|\le U^*z_c^{\mu+1}\bigg[&\frac{\e^{a_c+\Lambda+V^*/\sqrt{1-\varrho}}}{2\sqrt{\pi a_c}\,\big(1-\frac{\sqrt3}{2\varrho}\big)}\Big(\frac{\sqrt3}{2\varrho}\Big)^{P}\\
&+\frac{8}{\pi\sqrt{\e\,a_c}}\exp\Big(\frac\Lambda4+\frac{3\,(V^*)^{4/3}}{a_c^{1/3}}-0.2362\,(a_cP^2)^{1/3}\Big)\bigg].\end{aligned}
\]
\end{theorem}
\begin{proof}
\emph{Step 1: the contour.} Let $\Gamma$ run from $0$ along $z=\sigma z_c\e^{-i\pi/3}$ $(0\le\sigma\le\frac12)$, then along the circle $\re(1/z)=1/z_c$, $z=z_c/(1+is)$ with $s$ decreasing from $\sqrt3$ to $-\sqrt3$, and back to $0$ along $z=\sigma z_c\e^{i\pi/3}$.
With $w=z/z_c-1$: on the arc $|w|^2=s^2/(1+s^2)\le\frac34$; on the segments $|w|^2=1-\sigma+\sigma^2\le(1-\frac\sigma4)^2$. So $\Gamma\setminus\{0\}$ lies in the disc $|z-z_c|<z_c$.

\emph{Step 2: moving the contours.} If $z\in\Omega_k$ and $|\arg z|\ge\frac\pi3$, then $\re(1/z^2)\le-1/(2|z|^2)$, so by Corollary~\ref{cor:disc}
\[
\big|z^\mu\e^{a/z^2+nz}\Phi(z)\big|\le U_k|z|^\mu\exp\Big(-\frac{a}{2|z|^2}+\frac{V_k}{|z|}+n|z|\Big)\to0\qquad(z\to0).
\]
For small $r>0$ the circle $|z|=r$ meets $C_{h,k}$ in $r\e^{\pm i\phi_0}$, where $\frac\pi3<\phi_0<\frac\pi2$, and $\Gamma$ in $r\e^{\pm i\pi/3}$;
the two arcs of $|z|=r$ with $\frac\pi3\le|\arg z|\le\phi_0$ lie in $\Omega_k$. The parts of $C_{h,k}$ and of $\Gamma$ outside $|z|<r$, joined by these two arcs, form a closed curve in the half-plane $\re z>0$, in which the integrand is analytic. By Cauchy's theorem and $r\to0$,
$I_{h,k}(n)=\frac1{2\pi i}\int_\Gamma z^\mu\e^{a/z^2+nz}\Phi(z)\,dz$. In the same way, with $(z/z_c-1)^p$ in place of $\Phi$ and the circle $\re(1/z)=1/z_c$ in place of $C_{h,k}$,
Lemma~\ref{lem:wright} and the binomial theorem give $G_p=\frac1{2\pi i}\int_\Gamma z^\mu w^p\e^{a/z^2+nz}dz$.

\emph{Step 3: Cauchy's inequalities.} By Lemma~\ref{lem:circles}, $|\Phi_p|\le\frac{1}{\varrho^{p}}\,U^*\exp(V^*/\sqrt{1-\varrho})$ for $0<\varrho<1$. Hence for $z\in\Gamma\setminus\{0\}$, $P\ge0$ and $\varrho\in(|w|,1)$,
\begin{equation}\label{eq:tail}
\sum_{p\ge P}|\Phi_p|\,|w|^p\le U^*\exp\Big(\frac{V^*}{\sqrt{1-\varrho}}\Big)\frac{(|w|/\varrho)^P}{1-|w|/\varrho}.
\end{equation}
\emph{Step 4: the arc.} For $z=z_c/(1+is)$: $|z|\le z_c$, $|dz|\le z_c\,ds$, $\re(a/z^2)=a_c(1-s^2)$, $\re(nz)\le\Lambda$, $|w|\le\frac{\sqrt3}2$. By \eqref{eq:tail} with fixed $\varrho\in(\frac{\sqrt3}2,1)$ and $\int_{\mathbb R}\e^{-a_cs^2}ds=\sqrt{\pi/a_c}$, the arc contributes at most the first term of the bound.

\emph{Step 5: the segments.} For $z=\sigma z_c\e^{\pm i\pi/3}$, $0<\sigma\le\frac12$: $|z|^\mu\le z_c^\mu$, $|dz|=z_c\,d\sigma$, $\re(a/z^2)=-a_c/(2\sigma^2)$, $\re(nz)\le\Lambda/4$, $|w|\le1-\frac\sigma4$.
Take $\varrho=1-\frac\sigma8$ in \eqref{eq:tail}. Then $(|w|/\varrho)^P\le\e^{-P\sigma/8}$, $\frac{1}{1-|w|/\varrho}\le\frac8\sigma$, and
$\frac{V^*}{\sqrt{1-\varrho}}=\frac{2\sqrt2\,V^*}{\sqrt\sigma}\le\frac{a_c}{4\sigma^2}+\frac{3\,(V^*)^{4/3}}{a_c^{1/3}}$ (for $y>0$ the maximum of $y\,X^{1/4}-X$ over $X>0$ is $\frac{3}{4\sqrt[3]{4}}\,y^{4/3}$; apply this with $X=\frac{a_c}{4\sigma^2}$ and $y=4V^*/a_c^{1/4}$).
So the integrand is at most $U^*z_c^{\mu}\exp\big(\frac\Lambda4+\frac{3(V^*)^{4/3}}{a_c^{1/3}}\big)\cdot\frac8\sigma\exp\big(-\frac{a_c}{4\sigma^2}-\frac{P\sigma}8\big)$. Now $\frac1\sigma\,\e^{-a_c/(8\sigma^2)}\le\frac2{\sqrt{\e\,a_c}}$, and $\frac{a_c}{8\sigma^2}+\frac{P\sigma}8\ge\frac3{16}(2a_cP^2)^{1/3}\ge0.2362\,(a_cP^2)^{1/3}$. The segments have total $\sigma$-length $1$; this gives the second term.

\emph{Step 6.} For $P=0$, Steps 4 and 5 show that the integral $\int_\Gamma|z^\mu\e^{a/z^2+nz}|\sum_p|\Phi_p||w|^p\,|dz|$ is finite. Since $\Phi=\sum_p\Phi_pw^p$ on $\Gamma\setminus\{0\}$, term-by-term integration and Step 2 give $I_{h,k}(n)=\sum_p\Phi_pG_p$ with $\sum_p|\Phi_pG_p|<\infty$, and the remainder after the terms with $p<P$ is at most the sum of the bounds of Steps 4 and 5.
\end{proof}

\begin{lemma}\label{lem:psi0}
For real $x>0$, $\chi_0(x)=\fb(x)-\frac2x$ and $\chi_0(-x)=\fa(x)+\frac2x$. Hence, for real $c\ne0$, the function $w\mapsto\chi_0(c/(1+w))$ extends analytically to the disc $|w|<1$, and its Taylor coefficients $\chi_p(c)$ are real. Moreover, for real $z>0$,
\[
i\delta_{h,k}z+T_{h,k}(z)=\frac{k}{2\pi^2}\sum_{N\ge1}\sigma_{-2}(N)\Big[e\Big(-\frac{\bar hN}k\Big)\chi_0(x_N)+e\Big(\frac{\bar hN}k\Big)\chi_0(-x_N)\Big],
\]
where the series converges, in general only conditionally.
\end{lemma}
\begin{proof}
The first two identities follow from \eqref{eq:ab} and the definition of $\chi_0$ (recall $\Ei(-x)=-E_1(x)$ for $x>0$). The functions $\fa$ and $\fb$ are analytic in the right half-plane and real on the positive real axis, and $\re\frac{|c|}{1+w}>0$ for $|w|<1$; this gives the second assertion.
For the third, the $N$-th term on the right equals the $N$-th term of \eqref{eq:T} plus $\frac{k}{2\pi^2}\,\sigma_{-2}(N)\frac{2}{x_N}\big(e(\frac{\bar hN}k)-e(-\frac{\bar hN}k)\big)=\frac{ik^3z}{2\pi^4}\,\sigma_{-2}(N)\frac{\sin(2\pi\bar hN/k)}{N}$.
Write $N=dl$. The partial sums of $\sum_{l\ge1}\frac{\sin(2\pi lt)}{l}=-\pi((t))$ are bounded uniformly in $t$, and $\sum_d\frac1{d^3}<\infty$; hence, by dominated convergence,
\begin{multline*}
\sum_{N\ge1}\sigma_{-2}(N)\frac{\sin(2\pi\bar hN/k)}N=\sum_{d\ge1}\frac{1}{d^3}\sum_{l\ge1}\frac{\sin(2\pi\bar hdl/k)}l\\
=-\pi\sum_{d\ge1}\frac{((\bar hd/k))}{d^3}=-\frac{\pi}{k^3}\sum_{r=1}^{k-1}\Big(\!\Big(\frac{\bar hr}k\Big)\!\Big)\zeta\Big(3,\frac rk\Big)=2\pi^4\,\frac{\delta_{h,k}}{k^3},
\end{multline*}
the series on the left being convergent. So the additional terms add up to $\frac{ik^3z}{2\pi^4}\cdot2\pi^4\,\frac{\delta_{h,k}}{k^3}=i\delta_{h,k}z$.
\end{proof}

\begin{proof}[Proof of Theorem~\ref{thm:real}]
\emph{The coefficients.} Take $z_c=z_k$ in Theorem~\ref{thm:inner}, and let $\ell_p$ be the Taylor coefficients of $i\delta_{h,k}z+T_{h,k}(z)$ in $w=z/z_k-1$, so that $\Phi_p=\e^{c_{h,k}}\varphi_p$, where the $\varphi_p$ are the coefficients of $\exp(\sum_p\ell_pw^p)$; these satisfy $\varphi_0=\e^{\ell_0}$ and $p\,\varphi_p=\sum_{j=1}^{p}j\,\ell_j\varphi_{p-j}$ (differentiate the exponential).
At $z=z_k(1+w)$ we have $x_N=y_N/(1+w)$. By Lemma~\ref{lem:Tbound} the series \eqref{eq:T} converges uniformly on a neighbourhood of $z_k$, so its Taylor coefficients are the sums of the Taylor coefficients of its terms (Weierstrass). By Lemma~\ref{lem:psi0},
\[
[w^p]\,\fb\Big(\frac{y_N}{1+w}\Big)=\chi_p(y_N)+\frac{2\,[p\le1]}{y_N},\qquad [w^p]\,\fa\Big(\frac{y_N}{1+w}\Big)=\chi_p(-y_N)-\frac{2\,[p\le1]}{y_N},
\]
because $2(1+w)/y_N$ has the coefficients $\frac2{y_N}$ at $w^0$ and $w^1$. Also $i\delta_{h,k}z_k(1+w)$ contributes $i\delta_{h,k}z_k$ to $\ell_0$ and $\ell_1$. Writing $e(\pm\bar hN/k)=\cos\frac{2\pi\bar hN}k\pm i\sin\frac{2\pi\bar hN}k$, the terms $\pm\frac{2}{y_N}$ cancel in the real part and add in the imaginary part, which gives $\ell_p=\alpha_p+i\beta_p$ with \eqref{eq:alphabeta}. The series \eqref{eq:alphabeta} converge absolutely, because the series of the $p$-th Taylor coefficients of the terms of \eqref{eq:T} does: apply Cauchy's inequalities on a circle around $z_k$ to the terms, which are bounded there as in the proof of Lemma~\ref{lem:Tbound}.
The numbers $\alpha_p,\beta_p$ are real, since $\chi_p$ is real.

\emph{The functions $G_p$.} By the definition of $F_\lambda$ in Corollary~\ref{cor:series},
\[
F_{\mu+q}(n)=\frac{a^{(\mu+q+1)/2}}2\,W_{\frac12,\frac{\mu+q+3}2}(n\sqrt a),\qquad \frac{\mu+1}{2}=\frac{k+12}{24},\qquad \frac{\mu+q+3}2=\frac{k+36+12q}{24}.
\]
So $G_p$ is real and equals $\frac12(\zeta(3)/k^3)^{(k+12)/24}$ times the $q$-sum of the theorem, in which $\frac{\sqrt a}{z_k}=\frac1{z_k}\sqrt{\zeta(3)/k^3}$.

\emph{Summation.} By Proposition~\ref{prop:ford} and Theorem~\ref{thm:inner}, $\PL(n)=\sum_k\sum_h\e^{c_{h,k}-2\pi inh/k}\sum_p\varphi^{(h,k)}_pG_p$, where the series over $k$ and $h$ converges absolutely, and the finite $h$-sum may be taken inside the $p$-sum.
Since $-\bar h$ is an inverse of $k-h$, \eqref{eq:alphabeta} gives $\ell^{(k-h,k)}_p=\overline{\ell^{(h,k)}_p}$, hence $\varphi^{(k-h,k)}_p=\overline{\varphi^{(h,k)}_p}$; also $c_{k-h,k}=c_{h,k}$ and $\e^{-2\pi in(k-h)/k}=\overline{\e^{-2\pi inh/k}}$. So the terms of $h$ and $k-h$ are complex conjugate, their sum is $2\,\e^{c_{h,k}}r_p\cos(\frac{2\pi nh}k-\theta_p)\,G_p$, and the terms $h=0$ ($k=1$) and $2h=k$ ($k=2$) are real. This is the formula with $A_{k,p}(n)$, the factor $\frac12$ common to all $G_p$ being taken out of the sum over $k$.
\end{proof}

\section{Evaluation of the formula for \texorpdfstring{$n=10^4$}{n = 10000}}\label{sec:numerics}

\subsection{A form of the exponent for computation}
For $m\ge2$ put
\[
d_{h,k}(m)=-\frac{k}{2\pi^2}\,(m+1)\,(m-1)!\,\Big(\frac{k^2}{4\pi^2}\Big)^m\sum_{N\ge1}\frac{\sigma_{-2}(N)}{N^{m}}\Big[(-1)^me\Big(\frac{\bar hN}{k}\Big)+e\Big(-\frac{\bar hN}k\Big)\Big],
\]
and $d_{h,k}(1)=i\delta_{h,k}$. Writing $N=dl$ and using the Fourier series of the periodic Bernoulli functions $\widetilde B_m(t)=B_m(t-\lfloor t\rfloor)$ $(m\ge2)$ one finds
\[
d_{h,k}(m)=\frac{(m+1)\,k^{m-1}}{2\pi^2m\,(2\pi i)^m}\sum_{r=1}^{k}\widetilde B_m\Big(\frac{\bar hr}{k}\Big)\,\zeta\Big(m+2,\frac rk\Big),
\]
which also holds for $m=1$ with $\widetilde B_1(t)=((t))$; for example $d_{0,1}(2)=-\frac1{2880}$. For $J\ge1$ let
\[
\fa_J(x)=\fa(x)+\sum_{r=2}^{J}(-1)^r\,\frac{(r+1)\,(r-1)!}{x^{r}},\qquad \fb_J(x)=\fb(x)+\sum_{r=2}^{J}\frac{(r+1)\,(r-1)!}{x^{r}}\qquad(\re x>0),
\]
so that $\fa_1=\fa$ and $\fb_1=\fb$.

\begin{proposition}\label{prop:computing}
For $\re z>0$ and every $J\ge1$,
\[
i\delta_{h,k}z+T_{h,k}(z)=\sum_{m=1}^{J}d_{h,k}(m)z^m+\frac{k}{2\pi^2}\sum_{N\ge1}\sigma_{-2}(N)\Big[e\Big(\frac{\bar hN}{k}\Big)\fa_J(x_N)+e\Big(-\frac{\bar hN}{k}\Big)\fb_J(x_N)\Big].
\]
\end{proposition}
\begin{proof}
For $2\le r\le J$, $\frac{k}{2\pi^2}\sum_N\sigma_{-2}(N)\big[(-1)^re(\frac{\bar hN}k)+e(-\frac{\bar hN}k)\big]\frac{(r+1)\,(r-1)!}{x_N^{r}}=-d_{h,k}(r)z^r$, an absolutely convergent series. Add these finitely many identities to \eqref{eq:T}.
\end{proof}

\begin{lemma}\label{lem:abJ}
Let $\iota_m$ be as in Lemma~\ref{lem:abbound}; then $\iota_m\le2^{(m-3)/2}(2+\sqrt2)$. For $J\ge1$ and $\re x>0$,
\[
|\fa_J(x)|\le\frac{2\,(J+2)\,J!}{|x|^{J+1}},\qquad|\fb_J(x)|\le\frac{(J+2)\,J!+(J+1)!\,\iota_{J+2}+(J+2)!\,\iota_{J+3}}{|x|^{J+1}}+\pi|1+x|\,\e^{-\re x}.
\]
Consequently, for every $J\ge1$ and $\phi_0<\frac\pi2$, $\ T_{h,k}(z)=\sum_{m=2}^{J}d_{h,k}(m)z^m+O(|z|^{J+1})$ as $z\to0$ in the sector $|\arg z|\le\phi_0$.
\end{lemma}
\begin{proof}
Let $J_m$ and $\widetilde J_m$ be as in the proof of Lemma~\ref{lem:abbound}. The recurrence $J_m=\frac1x-\frac mxJ_{m+1}$ gives
$J_1=\sum_{j=0}^{J}\frac{(-1)^jj!}{x^{j+1}}+\frac{(-1)^{J+1}(J+1)!}{x^{J+1}}\,J_{J+2}$. Inserting this into $\fa(x)=1-\frac2x+(1-x)J_1$ and collecting the powers of $\frac1x$ we get
\[
\fa_J(x)=\frac{(-1)^J}{x^{J+1}}\Big[J!-(J+1)!\,(1-x)\,J_{J+2}\Big]=\frac{(-1)^J}{x^{J+1}}\Big[(J+2)\,J!-(J+1)!\,J_{J+2}-(J+2)!\,J_{J+3}\Big],
\]
where $xJ_{J+2}=1-(J+2)J_{J+3}$ was used. As $|J_m|\le\frac1{m-1}$, the first bound follows. In the same way, for $\im x\le0$,
\[
\fb_J(x)=-\frac{1}{x^{J+1}}\Big[(J+2)\,J!+(J+1)!\,\widetilde J_{J+2}+(J+2)!\,\widetilde J_{J+3}\Big]+\pi i(1+x)\e^{-x},
\]
and $|\widetilde J_m|\le\iota_m$; the case $\im x\ge0$ follows by conjugation. Since $r^2-\sqrt2\,r+1\ge\frac12$, we have $\iota_m\le2^{(m-3)/2}\iota_3$.
In the sector, $\re x_N\ge|x_N|\cos\phi_0$ and $|x_N|=4\pi^2N/(k^2|z|)$, so the last sum in Proposition~\ref{prop:computing} is $O(|z|^{J+1})$.
\end{proof}

These formulas were tested numerically. Theorem~\ref{thm:logM}, in the form of Proposition~\ref{prop:computing} with $J=16$, was compared with the $q$-series $\sum_m\sigma_2(m)q^m/m$ for the fractions $0/1$, $1/2$, $1/3$, $2/5$, $3/7$ and four points $z$ each, at $70$ digits working precision: the two sides differ by less than $10^{-40}$.
The closed form of $d_{h,k}(m)$ was compared with its definition for $m\le7$ and five fractions, and the terms of \eqref{eq:alphabeta} with the Taylor coefficients of the terms of \eqref{eq:T} for $p\le5$ and three centres $z_k$; all differences were below $10^{-40}$.
The bounds of Lemmas~\ref{lem:abbound}, \ref{lem:binet}, \ref{lem:Gbound}, \ref{lem:circles} and \ref{lem:abJ} and of Propositions~\ref{prop:uniform} and \ref{prop:disc} were also checked numerically at several thousand points.

\subsection{Method}\label{sec:method}
We evaluate Corollary~\ref{cor:fast}: the centres are $z_k=\frac{\lambda_n}{k}(\zeta(3)/n)^{1/3}$. For $n=10^4$ we have $\lambda_n=0.852149$ and $z_k=0.0420556/k$, which is $0.6764\,z_k^*$ in terms of the saddle points $z_k^*$ of the main term (Section~\ref{sec:centres}).
We use the denominators $k\le K=147$: by \eqref{eq:rem} these suffice for $n=10^4$ (the bound is $0.484$).
For each $k$ and each $0\le h\le k/2$ with $(h,k)=1$ we computed the numbers $\varphi^{(h,k)}_p$, hence $A_{k,p}(10^4)$, and the numbers
\[
G_p=\frac12\Big(\frac{\zeta(3)}{k^3}\Big)^{\frac{k+12}{24}}\sum_{q=0}^{p}(-1)^{p-q}\binom pq\Big(\frac{\sqrt a}{z_k}\Big)^{q}\,W_{\frac12,\frac{k+36+12q}{24}}\big(10^4\sqrt a\big)
\]
for $0\le p\le P'_k$, where $P'_k$ is somewhat larger than the index $P_k$ at which the series over $p$ is cut (see below).

\emph{The numbers $\ell_p=\alpha_p+i\beta_p$.} For a fixed fraction $h/k$ we used Proposition~\ref{prop:computing} at $z=z_k(1+w)$, where $x_N=y_N/(1+w)$. The polynomial $\sum_{m\le J}d_{h,k}(m)z_k^m(1+w)^m$ was expanded in powers of $w$, with the closed form of $d_{h,k}(m)$.
In the sum over $N$ only the terms with $N\le N_1$ were kept; their Taylor coefficients in $w$ were obtained from those of $\chi_0(\pm y_N/(1+w))$, which satisfy a three-term recurrence (a consequence of $\frac{d}{dx}\big[\e^{-x}\Ei(x)\big]=\frac1x-\e^{-x}\Ei(x)$), and from the finite sums in the definition of $\fa_J$ and $\fb_J$.
The omitted terms with $N>N_1$ are small at the centre, but what matters here are their Taylor coefficients in $w$. By Lemma~\ref{lem:abJ} and Cauchy's inequalities, the coefficients of index $p$ of $\fa_J(x_N)$, and of $\fb_J(x_N)$ without its exponentially small part, are at most of the order $(J+2)!\,2^{J/2}\sum_{i\le p}\binom{J+1}{i}\big/y_N^{J+1}$.
The exponentially small part $\pi(1+x_N)\e^{-x_N}$ in the bound for $\fb_J$ needs more care. By the generating function of the Laguerre polynomials $L_p$ \cite[(18.12.13)]{DLMF},
\[
(1+x_N)\,\e^{-x_N}=\e^{-y_N}\sum_{p\ge0}(-1)^p\Big[(1+y_N)\,L_p(y_N)-L_{p-1}(y_N)\Big]\,w^p\qquad(L_{-1}=0),
\]
and $|L_p(y)|\le\e^{y/2}$ for $y\ge0$ \cite[(18.14.8)]{DLMF}. So these coefficients are at most $(2+y_N)\,\e^{-y_N/2}$ in modulus, and by \cite[(18.15.14)]{DLMF} they are indeed of this order, and not of the order $\e^{-y_N}$, as soon as $p>y_N/4$; for $p\le y_N$ they are also at most $(2+y_N)\,\e^{-y_N}(2y_N)^p/p!$.
The numbers $N_1$ and $J$ were chosen such that, by these estimates and the computed sizes of the numbers $G_p$ and $\varphi_p$, the omitted terms change no product $\e^{c_{h,k}}\varphi^{(h,k)}_pG_p$ by more than about $10^{-26}$. This gave $1\le N_1\le14$ and $29\le J\le812$ (for $k=1$: $N_1=1$, $J=812$). The $\varphi_p$ are then the coefficients of $\exp\sum_p\ell_pw^p$.

\emph{The Wright values.} For each $k$, the numbers $W_{\frac12,s_q}(x)$ with $s_q=\frac{k+36+12q}{24}$ and $x=n\sqrt a$ were computed for $q=P'_k,\,P'_k+1,\,P'_k+2$ from the power series, and for smaller $q$ by the recurrence
\[
W_{\frac12,s-1}(x)=(s-1)\,W_{\frac12,s}(x)+\frac x2\,W_{\frac12,s+\frac12}(x)
\]
(compare the coefficients of $x^m$, using $\frac{1}{\Gamma(s-1+\frac m2)}=\frac{s-1+\frac m2}{\Gamma(s+\frac m2)}$), which is used in the direction of decreasing $s$, in which the values grow. The $q$-sums were then formed as the coefficients of the product of the power series $\sum_q\frac{1}{q!}\big(\frac{\sqrt a}{z_k}\big)^qW_{\frac12,s_q}(x)\,w^q$ and $\e^{-w}$, multiplied by $p!$ (a binomial convolution).

\emph{Truncation and precision.} The series over $p$ was cut at $P_k$, the largest index for which one of the products $|\e^{c_{h,k}}\varphi^{(h,k)}_pG_p|$, $0\le h\le k/2$, is at least $10^{-20}$. The products were computed up to an index $P'_k\ge P_k+\max\{12,\,P'_k/15\}$, and those with $P_k<p\le P'_k$ are all below $10^{-20}$.
The computation was done with Arb \cite{Johansson}, through the Python package \texttt{python-flint}. For every $k$ the working precision was the number of decimal digits of the largest product plus $66$ guard digits, plus allowances for the cancellation in the $q$-sums ($P'_k\log_{10}(1+z_k^*/z_k)$ digits), in the recurrence for the Taylor coefficients of $\chi_0(\pm y_N/(1+w))$ ($0.43\,\big(y_{N_1}+2\sqrt{y_{N_1}P'_k}\,\big)$ digits) and in the polynomial part; this was between $186$ and $1535$ digits.
The result is not a rigorous enclosure: the error radii are not carried through the recurrences, and the truncations in $p$, $N_1$ and $J$ rest on the estimates described above, not on proved error bounds.

\subsection{Results}
Table~\ref{tab:10000} lists, for selected $k$, the index $P_k$ at which the series over $p$ was cut, the contributions
\[
S_k(n)=\frac12\Big(\frac{\zeta(3)}{k^3}\Big)^{\frac{k+12}{24}}\sum_{p\le P_k}A_{k,p}(n)\sum_{q=0}^{p}(-1)^{p-q}\binom pq\Big(\frac1{z_k}\sqrt{\frac{\zeta(3)}{k^3}}\Big)^{q}\,W_{\frac12,\frac{k+36+12q}{24}}\Big(n\sqrt{\frac{\zeta(3)}{k^3}}\Big)
\]
of single denominators, and the errors of the partial sums. The sum over $k\le147$ is
\[
\sum_{k\le147}S_k(10^4)=\PL(10^4)+4.9\cdot10^{-14},
\]
where $\PL(10^4)$ was computed independently, in exact integer arithmetic, from the recurrence $n\PL(n)=\sum_{j=1}^{n}\sigma_2(j)\PL(n-j)$ (the logarithmic derivative of $M$).
So Theorem~\ref{thm:real} with $k\le147$ reproduces all $402$ digits of $\PL(10^4)=$
\begin{center}\small
\begin{minipage}{0.92\textwidth}\raggedright\ttfamily
4507497660 5330308637 2199169499 9953461588 3866958061 9420045012 1608518557 5910525617 1942614964 6500627581 8603036557 2808895663 8980819472 7240995221 6198330693 1918660842 8054429510 3412798701 8968387378 0770752700 3977474989 7203952518 6863152243 9639417989 1340698476 2737170469 5707240999 8904671927 6580572473 3878188470 1218705438 8518524187 0661205291 3827419789 3280824304 8402663718 9325848817 0887126479 9275459030 5309522858 21
\end{minipage}
\end{center}
\begin{table}[ht]
\centering\small
\begin{tabular}{r|r|r|r}
$k$&$P_k$&$S_k(10^4)$&$\sum_{j\le k}S_j(10^4)-\PL(10^4)$\\\hline
1 & 453 & $4.507\cdot10^{401}$ & $-5.92\cdot10^{198}$\\
2 & 248 & $5.916\cdot10^{198}$ & $9.65\cdot10^{130}$\\
3 & 181 & $-9.646\cdot10^{130}$ & $-1.87\cdot10^{97}$\\
4 & 148 & $1.873\cdot10^{97}$ & $-1.27\cdot10^{77}$\\
5 & 128 & $1.274\cdot10^{77}$ & $5.0\cdot10^{62}$\\
6 & 113 & $-5.003\cdot10^{62}$ & $2.0\cdot10^{52}$\\
7 & 106 & $-1.995\cdot10^{52}$ & $-1.17\cdot10^{46}$\\
8 & 97 & $1.173\cdot10^{46}$ & $4.84\cdot10^{39}$\\
9 & 92 & $-4.839\cdot10^{39}$ & $-3.27\cdot10^{35}$\\
10 & 87 & $3.268\cdot10^{35}$ & $3.57\cdot10^{31}$\\
15 & 73 & $-1.423\cdot10^{21}$ & $-5.84\cdot10^{19}$\\
20 & 68 & $1.180\cdot10^{14}$ & $4.11\cdot10^{12}$\\
30 & 62 & $-1.168\cdot10^{6}$ & $-2.49\cdot10^{4}$\\
40 & 56 & $88.16$ & $5.41$\\
50 & 52 & $0.1666$ & $0.0429$\\
60 & 46 & $-2.151\cdot10^{-4}$ & $2.83\cdot10^{-4}$\\
80 & 35 & $5.885\cdot10^{-7}$ & $4.92\cdot10^{-9}$\\
100 & 27 & $2.017\cdot10^{-9}$ & $2.96\cdot10^{-9}$\\
120 & 22 & $-2.765\cdot10^{-12}$ & $-7.91\cdot10^{-12}$\\
147 & 19 & $-1.480\cdot10^{-14}$ & $4.93\cdot10^{-14}$\\
\end{tabular}
\caption{Contributions $S_k(10^4)$ of single denominators $k$ to $\PL(10^4)$ from Corollary~\ref{cor:fast}, the indices $P_k$ at which the series over $p$ were cut, and the errors of the partial sums (selected $k$).}\label{tab:10000}
\end{table}

In all, $\sum_{k\le147}(P_k+1)=7228$ terms $A_{k,p}G_p$ were used, built from $108533$ products $\varphi^{(h,k)}_pG_p$ for the $3300$ fractions $h/k$ with $k\le147$ and $0\le h\le k/2$; $P_k$ falls from $453$ for $k=1$ and $248$ for $k=2$ to $87$ for $k=10$ and $19$ for $k=147$.
The whole computation took about one and a half minutes on one processor core.

\subsection{Checks}\label{sec:checks}
(i) \emph{The omitted denominators.} The same computation for $148\le k\le180$ gives $\sum_{148\le k\le180}S_k(10^4)=-4.9\cdot10^{-14}$ and
$\sum_{k\le180}S_k(10^4)-\PL(10^4)=2\cdot10^{-17}$. So the difference $4.9\cdot10^{-14}$ found above is the contribution of the omitted denominators $k>147$, far below the proved bound $0.484$ of \eqref{eq:rem}, and the computed sum is accurate to about $10^{-16}$.

(ii) \emph{The contour integrals.} The contributions of the denominators $k\le147$ were also computed directly from the integrals of Theorem~\ref{thm:main}. With $\rho=z_c/2$, $z_c=\min\{z_k^*,\,2\pi/k^2\}$, the circle $|z-\rho|=\rho$ is the line $\frac1z=\frac{1+is}{z_c}$, $s\in\mathbb R$, and the integral was evaluated by the trapezoidal rule in $s$, with the exponent from Proposition~\ref{prop:computing}, using \texttt{mpmath} \cite{mpmath} ($3300$ integrals, about one hour of processor time).
For every $k\le147$ the two values of $S_k(10^4)$ differ by less than $6\cdot10^{-16}$ in absolute value.

(iii) \emph{Other centres.} The whole computation was repeated with the centres $c\,z_k^*$ for $c=0.5$, $0.6$ and $1$, the last being the saddle points of the main term. For every $k\le147$ the values of $S_k(10^4)$ differ from those obtained with the centres of Corollary~\ref{cor:fast} by less than $2\cdot10^{-19}$, although the numbers $\varphi^{(h,k)}_p$ and $G_p$ are different. The numbers of terms are different; see Section~\ref{sec:choice}.

(iv) \emph{The remainder bound of Theorem~\ref{thm:inner}} is valid but far from sharp. For $h/k=0/1$, $n=100$ and the centre $z_c=z_1^*$, the remainder after $P=10,\ 60,\ 300$ terms is $2\cdot10^{-6}$, $6\cdot10^{-35}$, $3\cdot10^{-65}$, whereas the bound, minimized over $\varrho$, is $2\cdot10^{17}$, $1.5\cdot10^{14}$, $0.16$.

(v) \emph{Wright's formula.} The leading term of Wright's asymptotic expansion, displayed in Section~\ref{sec:background}, equals $1.000517\cdot\PL(10^4)$ for $n=10^4$.

\subsection{The choice of the centres}\label{sec:choice}
The contributions $S_k(n)$ do not depend on the centres $z_k$, but the numbers of terms of the series over $p$ do. The following description of this dependence is heuristic; it is supported by Table~\ref{tab:centres}. As in Section~\ref{sec:centres}, $z_k^*=(2\zeta(3)/(k^3n))^{1/3}$ is the saddle point of the main term $\e^{a/z^2+nz}$, and we write $z_k=c\,z_k^*$.

\emph{The numbers $G_p$.} By Step~2 of the proof of Theorem~\ref{thm:inner}, $G_p=\frac1{2\pi i}\int_\Gamma z^\mu\big(\frac{z}{z_k}-1\big)^p\,\e^{a/z^2+nz}\,dz$. If $z_k$ is much larger than $z_k^*$, then $\big(\frac{z}{z_k}-1\big)^p\approx(-1)^p\e^{-pz/z_k}$ near the saddle point, so that $|G_p|$ is roughly $|F_\mu(n-p/z_k)|$, the size of the main term with $n-p/z_k$ in place of $n$. So $|G_p|$ becomes small only when $p$ reaches $nz_k$; for the tops, $nz_k=2\pi n/k^2$. For example, for $k=1$, $n=10^4$ and $z_1=2\pi$ we find $\log_{10}|G_p|=401.7$, $397.4$, $375.4$, $348.1$, $258.7$, $34.0$ and $-13.2$ at $p=0$, $1000$, $6000$, $12000$, $30000$, $60000$ and $64000$.
If $z_k$ is comparable with $z_k^*$, the factor $\big(\frac{z}{z_k}-1\big)^p$ is small near the saddle point, and $|G_p|$ decreases from the beginning: for $k=1$, $n=10^4$ and the centre of Corollary~\ref{cor:fast}, $\log_{10}|G_p|=401.7$, $351.3$, $292.9$, $245.2$ and $204.3$ at $p=0$, $100$, $200$, $300$ and $400$.

\emph{The coefficients $\varphi_p$.} For small $p$ the $\varphi_p$ are governed by the divergent expansion of Remark~\ref{rem:series}(b), and they decrease rapidly. After this initial phase their moduli stay nearly constant, at roughly
\[
\e^{-y_1/2}=\exp\Big(-\frac{2\pi^2}{k^2z_k}\Big),
\]
which is the modulus of the dual nome $\e^{-4\pi^2/(k^2z)}$ on the circle $|z-z_k|=z_k$. This is the effect met in Section~\ref{sec:method}: the Taylor coefficients of $\pi(1+x_1)\e^{-x_1}$ are of the order $\e^{-y_1/2}$ for $p>y_1/4$.
For $k=1$, $n=10^4$ and the centre of Corollary~\ref{cor:fast} we find $|\varphi_p|=10^{-203.3}$, $10^{-203.2}$ and $10^{-203.5}$ at $p=300$, $400$ and $453$, while $\e^{-2\pi^2/z_1}=10^{-203.8}$; for the centre $z_1^*$, $|\varphi_{400}|=10^{-138.0}$ and $\e^{-2\pi^2/z_1^*}=10^{-137.9}$.

\emph{The number of terms.} Hence the series over $p$ has to be continued until $|G_p|\,\e^{-2\pi^2/(k^2z_k)}$ is below the tolerance. A centre near $z_k^*$ makes the first factor decrease fast, and a smaller centre makes the second factor smaller. The centres of Corollary~\ref{cor:fast}, the saddle points of the product $\e^{a/z^2+nz}\,\e^{-4\pi^2/(k^2z)}$ of the main term and of the dual nome, are a compromise between the two.

Table~\ref{tab:centres} shows the indices $P_k$, determined as in Section~\ref{sec:method}, for $n=10^4$ and several centres. For $k\le10$ the centres of Corollary~\ref{cor:fast} are within two terms of the smallest number in each row; the saddle points $z_k^*$ of the main term need about a quarter more terms, and for $c=1.5$ the numbers are almost twice as large. With the tops the numbers are larger by orders of magnitude when $k$ is small.

For larger $k$ smaller centres would save terms. There the terms are small, the tolerance $10^{-20}$ asks for a few digits only, and the factor $\e^{-2\pi^2/(k^2z_k)}$ is not small ($0.04$ for $k=147$ and the centre of Corollary~\ref{cor:fast}); a smaller centre lowers it. For $k=147$, for example, $P_k=9$ for the centre $0.4\,z_k^*$, $P_k=19$ for the centre of Corollary~\ref{cor:fast}, and $P_k=57$ for $z_k^*$.
Summed over $k\le147$, the numbers of terms are $6656$ for $c=0.5$, $6811$ for $c=0.6$, $7228$ for the centres of Corollary~\ref{cor:fast}, and $10258$ for the centres $z_k^*$.
So the best centre depends on $k$, and it depends on the tolerance as well. The centres of Corollary~\ref{cor:fast} have the same ratio $z_k/z_k^*$ for all $k$ and do not depend on the tolerance; they are close to the best ones for the denominators that need the most terms.

The centres $z_k'$ of Remark~\ref{rem:variant} take the large denominators into account: they are smaller than those of Corollary~\ref{cor:fast} by the factor $1+k/k_0$, where $k_0=149.4$ for $n=10^4$. They need $6471$ terms for $k\le147$, the smallest total among the centres that we tried; some of the indices are shown in Table~\ref{tab:centres}.
For $n=10$, $100$ and $1000$ and the denominators $k\le K$, where $K=62$, $65$ and $85$ is the smallest number for which \eqref{eq:rem} is below $\frac12$, they need $2330$, $2461$ and $3274$ terms, against $2758$, $2921$ and $3882$ for the centres of Corollary~\ref{cor:fast}. In all four cases the values of $S_k(n)$ agree with those of Corollary~\ref{cor:fast} within $3\cdot10^{-19}$.

For $n=10^5$ and $k=1$ (tolerance $10^{-18}$) the index is $3450$ for the centre of Corollary~\ref{cor:fast} ($c=0.8435$), $3423$ for $c=0.76$, which is the smallest among the centres tried ($c=0.70$, $0.76$, $0.8435$, $0.92$, $1$), and $3634$ for $c=1$.

\begin{table}[ht]
\centering\small
\begin{tabular}{r|rrrrrrrr|r|r}
$k$&$c=0.5$&$0.6$&$0.676$&$0.75$&$0.85$&$1$&$1.25$&$1.5$&$z_k'$&tops\\\hline
1 & 492 & 452 & 453 & 469 & 501 & 568 & 703 & 846 & 454 & 64667\\
2 & 267 & 249 & 248 & 256 & 277 & 312 & 382 & 460 & 250 & 16808\\
3 & 193 & 180 & 181 & 187 & 200 & 226 & 275 & 330 & 180 & 7847\\
5 & 133 & 126 & 128 & 132 & 142 & 157 & 192 & 230 & 126 & 3141\\
10 & 87 & 86 & 87 & 91 & 98 & 110 & 129 & 154 & 87 & 1009\\
20 & 66 & 64 & 68 & 70 & 78 & 86 & 101 & 121 & 67 & 406\\
50 & 44 & 48 & 52 & 53 & 57 & 64 & 79 & 92 & 44 & 140\\
100 & 23 & 23 & 27 & 31 & 36 & 46 & 63 & 101 & 22 & 47\\
\end{tabular}
\caption{The indices $P_k$ at which the series over $p$ are cut (tolerance $10^{-20}$) for $n=10^4$ and the centres $z_k=c\,z_k^*$. The column $c=0.676$ belongs to the centres of Corollary~\ref{cor:fast}, the column $c=1$ to the saddle points of the main term, the column $z_k'$ to the centres of Remark~\ref{rem:variant}, and the last column to the tops $z_k=2\pi/k^2$ of Corollary~\ref{cor:top}, for which $c=101.0/k$. For $k\le3$ the last column was obtained as described at the end of this section.}\label{tab:centres}
\end{table}

\emph{A model.} For the small denominators these numbers can be predicted. In the saddle-point approximation, $\log|G_p/G_0|\approx f_k\,E_c(\kappa)$, where $f_k=\frac32\,nz_k^*=\frac3k\big(\zeta(3)\,n^2/4\big)^{1/3}$ is the exponent of the main term, $\kappa=p/(nz_k^*)$, and
\[
E_c(\kappa)=\re\Big[\frac{2s}{3}+\frac{1}{3s^2}\Big]+\frac{2\kappa}{3}\,\log\Big|\frac sc-1\Big|-1 ;
\]
here $s=s_c(\kappa)$ is the root of $s^4+(\kappa-c)\,s^3-s+c=0$ which continues the root $s=1$ from $\kappa=0$ (once it has become complex, either of the two conjugate roots). Together with the size $\e^{-2\pi^2/(k^2z_k)}$ of the coefficients this gives the condition
\[
f_k\big(1+E_c(\kappa)\big)-\frac{2\pi^2}{k^2z_k}=\log\varepsilon
\]
for the index $p=\kappa\,nz_k^*$ at which the products fall below the tolerance $\varepsilon$. For $k=1$, $n=10^4$ and $\varepsilon=10^{-20}$ it gives $464$ for the centre of Corollary~\ref{cor:fast} and $580$ for $z_1^*$, against $453$ and $568$ in Table~\ref{tab:centres}, and for $n=10^5$ it gives the numbers above within one per cent.
For fixed $k$ and $\varepsilon$ and $n\to\infty$ the dual nome loses its influence, and $\lambda_n/2^{1/3}\to1$; the model then gives $P_k\approx2.2\,n^{2/3}/k$ for the centres of Corollary~\ref{cor:fast} and for the centres $z_k^*$ alike, one per cent more than the smallest value over all $c$, which belongs to $c\approx0.9$.
We have not tried to make this analysis rigorous. For fixed $k$, $c$ and $\varepsilon$, Theorem~\ref{thm:inner} shows that $O(n^{2/3})$ terms suffice.

\emph{The tops.} Corollary~\ref{cor:top} was evaluated with the same program for $n=10$, $100$ and $1000$ and the denominators $k\le K$, with $K=62$, $65$ and $85$ as above, and compared with Corollary~\ref{cor:fast}. For all these $k$ the two values of $S_k(n)$ differ by less than $3\cdot10^{-19}$, and both sums over $k\le K$ differ from $\PL(n)$ by $-1.6\cdot10^{-8}$, $-3.1\cdot10^{-8}$ and $-4.1\cdot10^{-10}$. These differences are the contributions of the denominators $k>K$: with the denominators $K<k\le K+200$ included (computed with the centres of Remark~\ref{rem:variant}), the sums differ from $\PL(n)$ by less than $10^{-18}$.
For $k=1$ the tops need $P_1=1368$, $1929$ and $7696$, that is, about $2\pi n$ terms and a tail of roughly $1300$ to $1400$ further terms, against $P_1=18$, $27$ and $77$ for the centres of Corollary~\ref{cor:fast}; summed over $k\le K$, the tops need $15008$, $16221$ and $26963$ terms, against $2758$, $2921$ and $3882$.

With the tops the program is slow when $k$ is small and $n$ is large, because many terms $N\le N_1$ of Proposition~\ref{prop:computing} ($N_1=123$ for $n=1000$ and $k=1$) have to be expanded up to $w^{P'_k}$; for $n=1000$ it took $19$ minutes, $15$ of them for $k=1$.
For $n=10^4$ and $k\le3$ the entries in the last column of Table~\ref{tab:centres} were therefore obtained in another way. By Theorem~\ref{thm:logM} the numbers $\e^{c_{h,k}}\varphi^{(h,k)}_p$ are the Taylor coefficients of $M\big(e(\frac hk)\e^{-z}\big)\,z^{-k/12}\,\e^{-a/z^2}$ at $z_k$. For the tops, where $\e^{a/z_k^2}$ is of moderate size, they can be computed in floating-point arithmetic (with $64$-bit mantissas) from $\Log M(q)=\sum_m\sigma_2(m)q^m/m$; the numbers $G_p$ were computed with Arb as before.
For $k\le3$ and $n=10$, $100$, $1000$, and for $k=5$, $10$ and $n=10^4$, this gives exactly the indices $P_k$ found with the program.

So Corollary~\ref{cor:top} is the simpler formula, and Corollary~\ref{cor:fast}, or its variant of Remark~\ref{rem:variant}, is the one to compute with.

The two programs used for this section, one for the series of Theorem~\ref{thm:real}, with the centres of Corollaries~\ref{cor:top} and~\ref{cor:fast}, of Remark~\ref{rem:variant}, or with centres $c\,z_k^*$, and one for the contour integrals of Theorem~\ref{thm:main}, are included as ancillary files with the arXiv version of this paper.

\section{Conclusion}\label{sec:conclusion}
The number of plane partitions has exact formulas of Rademacher type, although its generating function is not modular. Three facts carry the argument.

(1) Near every root of unity the function $\log M$ is known in closed form (Theorem~\ref{thm:logM}): besides the classical terms $\frac{\zeta(3)}{k^3z^2}+\frac k{12}\Log z+c_{h,k}$ it consists of the linear term $i\delta_{h,k}z$ and of the function $T_{h,k}$, an absolutely convergent series of exponential integrals of the multiples of $4\pi^2/(k^2z)$.
The formula holds in the whole half-plane $\re z>0$, on both sides of the Stokes line $\im z=0$. It also explains why the expansions at $z=0$ used before can only be asymptotic: the powers of the dual nome $\e^{-4\pi^2/(k^2z)}$ are hidden in the remainders of the divergent expansions of $E_1$ and $\Ei$ (Remark~\ref{rem:series}).

(2) Rademacher's path over the Ford circles can be used for $M$, because $|M|\le\e^{-k/100}$ on the Ford circle of $h/k$ for $k\ge3$ (Proposition~\ref{prop:uniform}). This gives the absolutely convergent formula \eqref{eq:main} with the explicit remainder \eqref{eq:rem}, by which $O(n^{1/3})$ denominators determine $\PL(n)$.

(3) Each contour integral is a convergent series of Wright functions with explicit real coefficients (Theorem~\ref{thm:real}), obtained by Taylor expansion at a point $z_k>0$, with an explicit bound for its remainder (Theorem~\ref{thm:inner}). The points $z_k$ can be chosen freely: the tops of the Ford circles give the simplest formula (Corollary~\ref{cor:top}), and the saddle points of the main term times the dual nome give series that converge fast (Corollary~\ref{cor:fast}). With the latter, the terms with $k\le147$ reproduce the $402$ digits of $\PL(10^4)$.

Some limitations should be stated plainly. The constants in \eqref{eq:rem} and in Theorem~\ref{thm:inner} are far from optimal: for $n=10^4$ the terms with $k>147$ add up to $5\cdot10^{-14}$, while the proved bound is $0.484$, and the series over $p$ converge much faster than Theorem~\ref{thm:inner} guarantees. That the centres of Corollary~\ref{cor:fast} are nearly the best ones for the small denominators rests on a heuristic analysis and on numerical experiments, not on a proof.
The computation of Section~\ref{sec:numerics} is a numerical illustration and not a certified evaluation: its truncations are not covered by error bounds, and the check is the agreement with the exact value and with the independent quadrature.
As a means of computing $\PL(n)$ the formula does not compete with the recurrence $n\PL(n)=\sum_{j=1}^n\sigma_2(j)\PL(n-j)$, and its terms are not elementary functions as in Rademacher's series for $p(n)$; its interest is structural.

Several questions remain open: sharp estimates for the contributions $S_k(n)$ of single denominators and for the coefficients $A_{k,p}(n)$, in particular the true number of denominators needed for a given $n$; a certified implementation based on Theorem~\ref{thm:inner} and Lemma~\ref{lem:abJ}; closed forms or recurrences for the coefficients $\varphi^{(h,k)}_p$; and the best choice of the centres $z_k$, with a proof of the asymptotic number of terms of the series over $p$ described in Section~\ref{sec:choice}.
The method (partial fractions of $\log M$, digamma functions, Laplace integrals) uses no modularity.

\section*{Acknowledgements}
This work was carried out in an extended dialogue with the AI models Claude Opus and Claude Fable (Anthropic), and the author thanks them.
The question of an exact formula of Rademacher type for $\PL(n)$, the course of the investigation and the choice of the results presented are due to the author; in particular the use of the circle method, the demand for convergent instead of asymptotic expansions, the series of Wright functions with real coefficients as the form of the main theorem, and the test case $n=10^4$.
The derivations and proofs, the numerical computations, the programs and the text were produced by Claude Opus and Claude Fable under the author's direction. The author takes full responsibility for the content of the paper.

\end{document}